\documentclass[11pt,reqno,a4paper]{amsart}
\usepackage[T1]{fontenc}
\usepackage[utf8]{inputenc}
\usepackage{natbib}
 \usepackage{amsgen, amstext,amsbsy,amsopn, amsthm, amsfonts,amssymb,amscd,amsmath,euscript,enumerate,url,verbatim,calc,tikz}
 \usepackage[dvipsnames]{xcolor}
\definecolor{darkblue}{rgb}{0,0,0.7}
\definecolor{darkred}{rgb}{0.7,0,0}
\usepackage[colorlinks=true, linkcolor=darkred, citecolor=darkblue, urlcolor=blue, pagebackref=true, breaklinks=true]{hyperref}
\usepackage[capitalise]{cleveref}
\usepackage{MnSymbol}
\usepackage{pgfkeys}
\usepackage{mathtools}
\usepackage{etex}
 \RequirePackage{etex}
\usepackage[left=1.2in,right=1.2in,bottom=1.5in]{geometry}

\usepackage{thmtools, thm-restate}
\usepackage{pst-node}

\usepackage{mathrsfs}
\usepackage{tikz-cd}

\usepackage{tikz}
\usepackage{tikz-network}
\usepackage{eqnarray,amsmath}

\let\emptyset\varnothing

\def\multiset#1#2{\ensuremath{\left(\kern-.3em\left(\genfrac{}{}{0pt}{}{#1}{#2}\right)\kern-.3em\right)}}

\usetikzlibrary{arrows}

 \usepackage{latexsym}
 \usepackage{graphics}
 \usepackage{color}
\usepackage{lastpage}
\usepackage{fancyhdr}
\usepackage{multirow}
\usepackage[T1]{fontenc}
\usepackage[utf8]{inputenc}
\allowdisplaybreaks
\usepackage{graphicx}
\graphicspath{ {F:/IMAGES/} }

\makeatletter
\def\oversortoftilde#1{\mathop{\vbox{\m@th\ialign{##\crcr\noalign{\kern3\p@}%
      \sortoftildefill\crcr\noalign{\kern3\p@\nointerlineskip}%
      $\hfil\displaystyle{#1}\hfil$\crcr}}}\limits}

\def\sortoftildefill{$\m@th \setbox\z@\hbox{$\braceld$}%
  \braceld\leaders\vrule \@height\ht\z@ \@depth\z@\hfill\braceru$}

\makeatother

 \newcommand{\A}{\mathcal{A}}

 \newcommand{\G}{\mathcal{G}}

 \newcommand{\NI}{\mathcal{N}}
 \newcommand{\V}{\mathrm{v}}
  \newcommand{\K}{\mathbb{K}}
  \newcommand{\N}{\mathbb{N}}
 
   \newcommand{\D}{\mathcal{D}}
  \newcommand{\dist}{\mathrm{dist}}

  \newcommand{\pd}{\operatorname{pd}}

  \newcommand{\Ass}{\operatorname{Ass}}

 \newcommand{\Min}{\operatorname{Min}}
 \newcommand{\supp}{\operatorname{supp}}

  \newcommand{\reg}{\operatorname{reg}}

   \newcommand{\lcm}{\operatorname{lcm}}

 \newcommand{\Tor}{\operatorname{Tor}}

\newcommand{\proset}{\,\mathrel{\lower 4pt\hbox{$\scriptscriptstyle/$}
\mkern -14mu\subseteq }\,} 

 \newtheorem{theorem}{Theorem}[section]
 \newtheorem{corollary}[theorem]{Corollary}
 \newtheorem{lemma}[theorem]{Lemma}
 \newtheorem{proposition}[theorem]{Proposition}

\usepackage{amsmath}

\usepackage{hyperref}

 \theoremstyle{definition}
 
 \newtheorem{remark}[theorem]{Remark}
 \newtheorem{definition}[theorem]{Definition}

 \newtheorem{example}[theorem]{Example}

\title[On the v-number and regularity of powers of Closed neighborhood ideals]{On the v-number and regularity of powers of Closed neighborhood ideals}

\author{Partha Phukan, Amit Roy, and Kamalesh Saha}



\address{Department of Mathematics, Indian Institute of Technology Kharagpur,
         721302, India}
\email{p.partha.24@kgpian.iitkgp.ac.in}
\address{Department of Mathematics, SRM University-AP,
         Amaravati 522240, Andhra Pradesh, India}
         \email{amit.r@srmap.edu.in}
\email{amitiisermohali493@gmail.com}
\address{Department of Mathematics, SRM University-AP,
         Amaravati 522240, Andhra Pradesh, India}
\email{kamalesh.saha44@gmail.com}
\email{kamalesh.s@srmap.edu.in}

\begin{document}

\maketitle

\begin{abstract}
Let $\mathcal{N}_G$ denote the closed neighborhood ideal of a finite
simple graph $G$ in $R=\mathbb{K}[V(G)]$. We investigate the
$\mathrm{v}$-numbers of $\mathcal{N}_G$ and its powers in relation to
Castelnuovo-Mumford regularity. We establish
$\mathrm{v}(\mathcal{N}_G)\leq\operatorname{reg}(R/\mathcal{N}_G)$
for perfect, codismantlable, simplicial, Cameron-Walker, and
unicyclic graphs. For perfect and codismantlable graphs, the
regularity is bounded below by the vertex cover number, while
for simplicial and Cameron-Walker graphs, the regularity and
projective dimension coincide with the vertex cover and
independence numbers, respectively. For unicyclic graphs, we establish a combinatorial formula for the regularity in terms of matching number and the vertex cover number. We derive bounds for the
$\mathrm{v}$-numbers of ordinary and symbolic powers and show
that, for graphs with a leaf and no isolated vertices, both
asymptotic slopes and the Waldschmidt constant equal $2$.
For paths $P_n$ with $n\geq2$, we obtain the exact formula
$\mathrm{v}(\mathcal{N}_{P_n}^{k})=2(k-1)+\lceil n/3\rceil$
for every $k\geq1$. Finally, we establish
$\mathrm{v}(\mathcal{N}_G^k)\leq
\operatorname{reg}(R/\mathcal{N}_G^k)$
for all $k\geq1$ when $G$ is chordal or unicyclic, or
$\mathcal{N}_G$ has an independent set of generators, and
extend this comparison to both ordinary and symbolic powers
for sufficiently large $k$ when $G$ has a leaf and no
isolated vertices.
\end{abstract}

\section{Introduction}

The notion of the neighborhood complex of a graph originated in
Lov\'asz's celebrated proof of Kneser's conjecture
\cite{Lovasz1978}. Since then, the topological properties of
neighborhood complexes and dominance complexes have been studied
extensively. In this context, Matsushita and Wakatsuki
\cite{MatsushitaWakatsuki} established a connection between these
two complexes by showing that the dominance complex of a graph
$G$ is the combinatorial Alexander dual of the neighborhood
complex of its complement $G^c$. More recently, researchers in
combinatorial commutative algebra have turned their attention to
the algebraic properties of the Stanley-Reisner ideals of
dominance complexes. These ideals, known as closed neighborhood
ideals, were first studied by Sharifan and Moradi in \cite{SM20}.
In this paper, we investigate and compare the Castelnuovo-Mumford regularity and the $\mathrm{v}$-number of closed neighborhood ideals of graphs. We also study the behavior of these invariants under ordinary and symbolic powers.

Let $G$ be a finite simple graph with vertex set
$V(G)=\{x_1,\ldots,x_n\}$, and let $R=\K[x_1,\ldots,x_n]$ be the
polynomial ring over a field $\K$. For each $v\in V(G)$, write
$N_G[v]$ for the set consisting of $v$ and its neighbors. The closed neighborhood ideal $\mathcal{N}_G$ is generated by the monomials
obtained by taking, for each vertex of $G$, the product of the variables in
its closed neighborhood (see \Cref{known results3}).
The connection with domination follows directly from this definition.
A set $D\subseteq V(G)$ dominates $G$ precisely when it intersects every
closed neighborhood. Honeycutt and Sather-Wagstaff \cite{HSW22} showed that the irredundant
irreducible decomposition of $\mathcal{N}_G$ is the intersection of the
prime ideals $(x_i\mid x_i\in D)$ as $D$ ranges over the minimal
dominating sets of $G$. The description of the minimal primes of $\mathcal{N}_G$ in terms of
dominating sets illustrates how the combinatorics of $G$ determines the
algebraic structure of the ideal $\mathcal{N}_G$. 

Our focus is on two algebraic invariants associated with the closed neighborhood ideal $\mathcal{N}_G$, namely, its $\mathrm{v}$-number, denoted by $\mathrm{v}(\mathcal{N}_G)$, and the Castelnuovo-Mumford regularity of its quotient ring, denoted by $\operatorname{reg}(R/\mathcal{N}_G)$. The notion of the $\mathrm{v}$-number (see \Cref{v-number}) is relatively new in the literature, having been introduced in 2020 in the study of Reed-Muller-type codes \cite{cstpv20}. Since its introduction, this invariant has attracted considerable attention from researchers. In particular, considerable interest has been devoted to investigating the relationship between the $\mathrm{v}$-number of monomial ideals and their Castelnuovo-Mumford regularity; see, for instance, \cite{BMS2026, civan23, ficsimon25, KNS2025, mrv25, Saha2024, sahakotal24, SahaSen2022}. Jaramillo-Velez, L{\'o}pez, and San-Jos{\'e}
gave a combinatorial description of $\mathrm{v}(\mathcal{N}_G)$ in
terms of minimal dominating sets and their private neighbors
(\Cref{v number comb closed nbd}). They used this description to compare the
two invariants, proving that
\(
    \mathrm{v}(\mathcal{N}_G)\leq\reg(R/\mathcal{N}_G)
\)
whenever $G$ is chordal, bipartite, or very well-covered
\cite[Theorem~4.8]{VLS26}, and conjectured that the same inequality
holds for every connected simple graph \cite[Conjecture~4.9]{VLS26}. We establish the conjecture for perfect,
codismantlable, and simplicial graphs
(\Cref{cor:v-regularity-graph-classes}). The same corollary
applies to graphs whose matching and induced matching numbers coincide,
including Cameron-Walker graphs. The unicyclic case follows from \Cref{thm:unicyclic-powers}.

Next, we turn to the behaviour of the $\mathrm{v}$-number under ordinary and symbolic powers of the closed neighborhood ideal. For graphs with a leaf and no isolated vertices, we obtain bounds for the $\mathrm{v}$-numbers of ordinary and symbolic powers and determine their asymptotic slopes as follows.
\begin{theorem}[\Cref{thm:leaf-stability}]
Let \(G\) be a graph with a leaf and no isolated vertices. Then for each positive integer $k$, we have
\begin{itemize}
    \item[(i)] $2k - 1 \le \mathrm{v}(\mathcal{N}_G^k)\le 2(k-1) + \mathrm{v}(\mathcal{N}_G)$.

    \item[(ii)] $2k - 1 \le\ \mathrm{v}(\mathcal{N}_G^{(k)}) \le 2(k-1) + \mathrm{v}(\mathcal{N}_G)$.

    \item[(iii)] $\lim_{k \to \infty} \frac{\mathrm{v}(\mathcal{N}_G^k)}{k} = \lim_{k \to \infty} \frac{\mathrm{v}(\mathcal{N}_G^{(k)})}{k} = 2.$

    \item[(iv)] The Waldschmidt constant \(
    \widehat{\alpha}(\mathcal{N}_G)=2.
    \)
\end{itemize}
\end{theorem}
\noindent For an arbitrary connected simple graph, we obtain the following bounds.
\begin{theorem}[\Cref{thm:v-stability}]
Let \(\mathcal{N}_G\) be the closed neighborhood ideal of a connected simple graph \(G\). Then
\begin{itemize}
    \item[(i)] $\operatorname{indeg}(\mathcal{N}_G^{k}) - 1 \le \mathrm{v}(\mathcal{N}_G^k) \le \mathrm{v}(\mathcal{N}_G) + (k-1)\min\{\mathrm{v}(\mathcal{N}_G) + 1,\ \Delta(G) + 1\},$

    \item[(ii)] $\operatorname{indeg}(\mathcal{N}_G^{(k)}) - 1 \le \mathrm{v}(\mathcal{N}_G^{(k)})\le \mathrm{v}(\mathcal{N}_G) + (k-1)\min\{\mathrm{v}(\mathcal{N}_G) + 1,\ \Delta(G) + 1\}$
\end{itemize}
where \(\Delta(G)\) denotes the maximum degree of a vertex in \(G\). 
\end{theorem}
\noindent For path graphs, we extend the formula for the first power
\cite[Theorem~5.1]{JLSS2026} to every ordinary power and symbolic power.
\begin{theorem}[\Cref{thm:path-powers}]
Let $P_n$ be a path graph on $n\geq 2$ vertices. Then
\[
\mathrm{v}(\mathcal{N}_{P_n}^{(k)})=\mathrm{v}(\mathcal{N}_{P_n}^k)
=2(k-1)+\left\lceil\frac{n}{3}\right\rceil
\]
for every integer $k\geq 1$.
\end{theorem}
Castelnuovo-Mumford regularity has long been a central invariant in
the study of graded ideals. More recently, several authors have
investigated the regularity of $R/\mathcal{N}_G$
\cite{CJRS2025,SM20,MS26}. Chakraborty, Joseph, Roy, and Singh
\cite{CJRS2025} proved that the matching number $a(G)$ is a lower
bound for $\reg(R/\mathcal{N}_G)$ for every finite simple graph $G$,
with equality when $G$ is a forest. Since $a(G)=\tau(G)$ for a forest
by K\"onig's theorem, their formula can also be expressed in terms of
the vertex cover number $\tau(G)$. Moradi and Sharifan extended the
result in this form to chordal graphs, proving that
$\reg(R/\mathcal{N}_G)=\tau(G)$ for every chordal graph $G$
\cite[Theorem~3.2]{MS26}.

For a unicyclic graph, we show that the vertex cover number provides
an upper bound for regularity. Together with the matching-number lower
bound, this leaves only two possible values for $\reg(R/\mathcal{N}_G)$.
\begin{theorem}[\Cref{reg unicyclic}]
Let $G$ be a unicyclic graph with unique cycle $C_n$.
Then
\[
\operatorname{reg}(R/\mathcal{N}_G)=
\begin{cases}
a(G), & \text{if } n\equiv 1\pmod{4},\\
\tau(G), & \text{otherwise}.
\end{cases}
\]
In particular, $a(G)\leq \operatorname{reg}(R/\mathcal{N}_G)\leq a(G)+1$.
\end{theorem}
We then consider graphs whose matching number coincides with their
induced matching number. This class includes Cameron-Walker graphs.
For graphs in this class, we determine both the regularity and the
projective dimension of $R/\mathcal{N}_G$.

\begin{theorem}[\Cref{thm:cameron-walker}, \Cref{thm: simplicial graph}]
Let $G$ be a graph such that either $\nu(G)=a(G)$, where $\nu(G)$ and $a(G)$ denote the induced matching number and the matching number of $G$, respectively, or $G$ is simplicial. Then
\[
    \operatorname{reg}(R/\mathcal{N}_G)=\tau(G)
    \qquad\text{and}\qquad
    \operatorname{pd}(R/\mathcal{N}_G)=\alpha(G),
\]
where $\tau(G)$ and $\alpha(G)$ denote the vertex cover number and the independence number of $G$, respectively.
\end{theorem}
Finally, we show that the vertex cover number gives a lower bound for
regularity for perfect and codismantlable graphs.
\begin{theorem}[\Cref{co-chordal weakly chordal}, \Cref{thm:codismantlable-regularity}]
Let $G$ be a perfect graph or a codismantlable graph. Then
\[
    \reg(R/\mathcal{N}_G)\geq \tau(G).
\]
\end{theorem}
Perfect graphs include the weakly chordal graphs. Meanwhile, Codismantlable graphs include chordal graphs,
$(C_4,C_5)$-free vertex-decomposable graphs, $(C_4,C_5,C_7)$-free
well-covered graphs, and bipartite vertex-decomposable graphs
\cite[Corollaries~4, 9, and~16, Theorem~14]{BC2014}. It also includes
every graph whose matching number equals its induced matching number \cite[Theorem~30]{BC2014}.

We also compare the $\mathrm{v}$-number and regularity for powers of
closed neighborhood ideals. For chordal and unicyclic graphs, we prove
that \(\mathrm{v}(\mathcal{N}_G^k)\leq\reg(R/\mathcal{N}_G^k)\) for
every \(k\geq 1\) (\Cref{cor:chordal-powers} and \Cref{thm:unicyclic-powers} respectively).
If \(\mathcal{N}_G=(m_{a,G}:a\in A)\) for an independent set
\(A\subseteq V(G)\), \Cref{thm:independent-generators-powers}
gives the sharper bounds
\[
    \mathrm{v}(\mathcal{N}_G^k)
    \leq \tau(G)+(k-1)|N_G[a]|
    \leq \reg(R/\mathcal{N}_G^k)
    \qquad (a\in A,\ k\geq 1).
\]
Finally, if \(G\) has a leaf and no isolated vertices, we prove that
\(\mathrm{v}(J)\leq\reg(R/J)\) for both \(J=\mathcal{N}_G^k\) and
\(J=\mathcal{N}_G^{(k)}\) whenever
\(k\geq\max\{1,\mathrm{v}(\mathcal{N}_G)-1\}\). If the leaves dominate
\(G\), equality holds for every \(k\geq 1\) in both cases
(\Cref{prop:leaf-asymptotic} and~\Cref{prop:leaf-asymptotic-symbolic}).

The paper is organized as follows. In \Cref{section 2}, we recall some preliminary notions from graph theory and commutative algebra. In \Cref{Section 3}, we study the $\mathrm{v}$-numbers of powers of closed neighborhood ideals of graphs. In \Cref{section 4}, we investigate the regularity of closed neighborhood ideals and compare it with their corresponding $\mathrm{v}$-numbers. Finally, in \Cref{section 5}, we compare the $\mathrm{v}$-numbers and regularities of powers of closed neighborhood ideals for various classes of graphs.

\section{Preliminaries}\label{section 2}

In this section, we recall some notions and results from graph
theory and commutative algebra that will be used throughout the
article.

\subsection{Graph theoretic notions}\label{graph}

For the standard terminology in graph theory, we refer the
reader to \cite{ChartrandZhang2005, Die25}. Throughout this
article, all graphs are assumed to be finite and simple.
For a graph $G$, we denote its vertex set and edge set by
$V(G)$ and $E(G)$, respectively. For $X\subseteq V(G)$,
let $G[X]$ denote the induced subgraph of $G$ on $X$, and
let $G\setminus X=G[V(G)\setminus X]$. For $x\in V(G)$
and $e\in E(G)$, we denote the vertex deletion and edge
deletion by $G\setminus x$ and $G\setminus e$, respectively.
A subgraph $H$ of $G$ is called a {\it spanning subgraph}
if $V(H)=V(G)$. For a vertex $x$ in a graph $G$, we denote its (open) neighborhood and closed
neighborhood by $N_G(x)$ and $N_G[x]$, respectively.
For $W\subseteq V(G)$, we set
$N_G[W]=\bigcup_{x\in W}N_G[x]$. We denote the degree
of $x$ by $\deg_G(x)$ and the maximum degree of $G$
by $\Delta(G)$. Whenever the underlying graph is clear
from the context, we omit the subscript $G$.

We denote the independence number, vertex cover number,
matching number, and induced matching number of $G$ by
$\alpha(G)$, $\tau(G)$, $a(G)$, and $\nu(G)$, respectively.
Recall that $\alpha(G)+\tau(G)=|V(G)|$. A matching
$M$ of $G$ is called an {\it induced matching} if
$E(G[W])=M$, where $W=\bigcup_{e\in M}e$. A subset $D\subseteq V(G)$ is called a {\it dominating set}
of $G$ if $N_G[D]=V(G)$. A dominating set is called a
{\it minimal dominating set} if none of its proper subsets
is a dominating set of $G$. The minimum cardinality of a
dominating set of $G$ is called the {\it domination number}
and is denoted by $\gamma(G)$. We denote the collection
of all minimal dominating sets of $G$ by $\mathcal M(G)$.
For two subsets $U,D\subseteq V(G)$, we say that $U$
dominates $D$ if $D\subseteq N_G[U]$. For
$D\subseteq V(G)$, we set
\[
P_N(D)=\{v\in V(G):|N_G[v]\cap D|=1\}.
\]
A vertex $v\in P_N(D)$ is called an {\it external private
neighbor} of $D$ if $v\notin D$, and a {\it self-private
neighbor} of $D$ otherwise.

We denote the path and cycle graphs on $n$ vertices by
$P_n$ and $C_n$, respectively, and the star graph on $n+1$
vertices by $S_{n+1}$. A graph whose connected components
are star graphs is called a {\it star forest}. A graph
obtained by identifying one vertex from each of a collection
of pairwise disjoint triangles is called a {\it star triangle}.
For two vertices $x,y$ of a connected graph $G$, we denote
their distance by $\dist_G(x,y)$. For a nonempty subgraph
$H$ of $G$, we set
$\dist_G(x,H)=\min\{\dist_G(x,y):y\in V(H)\}$. A vertex $x$ in a graph $G$ is called a {\it simplicial vertex}
if $N_G[x]$ is a clique. A graph $G$ is called a
{\it simplicial graph} if every vertex of $G$ belongs to
the closed neighborhood of some simplicial vertex of $G$.
We denote the clique number and chromatic number of $G$
by $\omega(G)$ and $\chi(G)$, respectively. Recall that
a graph $G$ is called {\it perfect} if
$\chi(H)=\omega(H)$ for every induced subgraph $H$ of $G$
(see \cite{Die25}).

\subsection{Commutative algebra notions}\label{algebra}

For the standard terminology in commutative algebra, we refer the reader to
\cite{HHBook}. Throughout this article,
$R=\K[x_1,\ldots,x_n]$ is equipped with the standard $\N$-grading.
For a monomial ideal $I$ of $R$, we denote its unique
minimal monomial generating set by $\G(I)$ and its
initial degree by
$\operatorname{indeg}(I)=\min\{\deg(m):m\in\G(I)\}$,
provided $I\neq 0$. For a monomial
$m=\prod_{i=1}^n x_i^{b_i}$ and a subset
$D\subseteq\{x_1,\ldots,x_n\}$, we set
$\supp(m)=\{x_i:b_i>0\}$ and, following \cite{CHJV2026},
$\deg_D(m)=\sum_{x_i\in D}b_i$.
For a variable $x$ of $R$, we write $(I,x)=I+(x)$.

For a nonzero finitely generated graded $R$-module $M$, we denote its {\it graded Betti numbers} by $\beta_{i,j}^R(M):=\dim_{\K}\Tor_i^R(M,\K)_j$. Equivalently, these numbers can be read off from the graded minimal free resolution of $M$. We omit the superscript $R$ whenever the underlying polynomial ring is clear from the context. Recall that the projective dimension and the Castelnuovo-Mumford regularity of $M$ are given by
\[
\pd(M)=\max\{i:\beta_{i,j}(M)\neq 0
\text{ for some }j\}
\quad\text{and}\quad
\reg(M)=\max\{j-i:\beta_{i,j}(M)\neq 0\},
\]
respectively. The following lemma will be useful in the
subsequent sections.

\begin{lemma}\textup{\cite[Corollary 4.8]{CHHKTT19}}
\label{lem:regularity-colon}
Let $I\subseteq R$ be a monomial ideal and $x$ be a variable
of $R$ appearing in some generator of $I$. Then
\begin{itemize}
    \item[(i)] $\reg(R/I)\leq
    \max\{\reg(R/(I:x))+1,\reg(R/(I,x))\}$,
    \item[(ii)] $\reg(R/(I,x))\leq\reg(R/I)$.
\end{itemize}
\end{lemma}

Let $G$ be a graph and let $R=\K[V(G)]$. For a subset
$A\subseteq V(G)$, we set $P_A=(x:x\in A)$ and
$\mathbf{x}_A=\prod_{x\in A}x$, with the convention
$\mathbf{x}_{\emptyset}=1$.

\begin{definition}\label{known results3}
Let $G$ be a graph. For each $v\in V(G)$, we set
$m_{v,G}=\prod_{y\in N_G[v]}y$. The {\it closed neighborhood
ideal} of $G$ (see \cite{SM20}), denoted by $\mathcal{N}_G$,
is the square-free monomial ideal
\[
\mathcal{N}_G=(m_{v,G}:v\in V(G))
\]
of $R=\K[V(G)]$.
\end{definition}

We say that $\mathcal{N}_G$ has an {\it independent set of
generators} if there exists an independent set
$A\subseteq V(G)$ such that
$\mathcal{N}_G=(m_{a,G}:a\in A)$.
We denote the edge ideal of $G$ by
$I(G)=(xy:\{x,y\}\in E(G))$. Observe that if $G$ is a
star graph with at least one edge, then $I(G)=\mathcal{N}_G$.

The {\it dominance complex} of a graph $G$, denoted by
$\D(G)$, is the simplicial complex
$\D(G)=\{A\subseteq V(G):
V(G)\setminus A\text{ is a dominating set of }G\}$
(see \cite{MatsushitaWakatsuki}). Note that
$\mathcal{N}_G$ is precisely the Stanley-Reisner ideal
of $\D(G)$. By \cite{HSW22}, the irredundant primary
decomposition of $\mathcal{N}_G$ is given by
$\mathcal{N}_G=\bigcap_{D\in\mathcal M(G)}P_D$,
where $\mathcal{M}(G)$ is the collection of all minimal dominating sets of $G$.
In particular,
$\Ass(\mathcal{N}_G)=\Min(\mathcal{N}_G)
=\{P_D:D\in\mathcal M(G)\}$.

Recall that for a square-free monomial ideal $I$ of $R$,
its $k$-th {\it symbolic power} is given by
$I^{(k)}=\bigcap_{\mathfrak p\in\Min(I)}\mathfrak p^k$
(see \cite{HerzogHibiTrung2007}). Consequently,
\[
\mathcal{N}_G^{(k)}
=\bigcap_{D\in\mathcal M(G)}P_D^k.
\]
A square-free monomial ideal $I$ is said to be
{\it normally torsion-free} if $I^k=I^{(k)}$ for every
$k\geq 1$. For a nonzero proper square-free monomial ideal
$I$, its {\it Waldschmidt constant} is defined by
$\widehat{\alpha}(I)=\lim_{k\to\infty}
\operatorname{indeg}(I^{(k)})/k$.

In the final part of this section, we recall the definition
of the $\mathrm{v}$-number and its combinatorial
interpretation for closed neighborhood ideals.
\begin{definition}\label{v-number}
Let $I$ be a proper graded ideal of $R$. The
{\it Vasconcelos invariant}, also called the
{\it $\mathrm{v}$-number} of $I$, is defined by
\[
\mathrm{v}(I)=\min\{\deg(f): f\in R\text{ is nonzero
and homogeneous, and }(I:f)\in\Ass(I)\}.
\]
\end{definition}
\begin{theorem}\textup{\cite[Theorem 3.6]{VLS26}}
\label{v number comb closed nbd}
Let $G$ be a simple connected graph. Then
\[
\mathrm{v}(\mathcal{N}_G)
=\min\left\{
|N[U]\setminus D|
\,\middle|\,
\begin{array}{l}
D\in\mathcal M(G),\ U\subseteq P_N(D),\\
U\text{ dominates }D
\end{array}
\right\}.
\]
\end{theorem}

\section{$\V$-number of powers of the ideal}\label{Section 3}
In this section, we establish bounds for the \(\mathrm{v}\)-numbers of ordinary and symbolic powers of closed neighborhood ideals of connected simple graphs. We also determine the asymptotic slopes of these \(\mathrm{v}\)-numbers for graphs with at least one leaf and no isolated vertices. Furthermore, for path graphs, we obtain explicit formulas for the \(\mathrm{v}\)-numbers of all ordinary and symbolic powers.

We begin with the following elementary observation, which will be used in the subsequent results of this section.
\begin{lemma}\label{power colon lemma}
    Let $I$ be a monomial ideal in $R$ and $m\in \G(I)$ such that $m$ is squarefree and $|\supp(m)|= 2$. Suppose there exists some variable $x\in \supp(m)$ such that $x\notin \supp(m')$ for all $m'\in \G(I)\setminus \{m\}$. Then for each $t\ge 0$, $(I^{t+1}:m)=I^t$.
\end{lemma}
\begin{proof}
   Observe that $(I:m)=R$. Thus, we may assume $t\ge 1$. Let $m=xy_1$, where $x\notin \supp(m')$ for all $m'\in \G(I)\setminus \{m\}$. It is easy to see that $I^t\subseteq (I^{t+1}:m)$.  Now, let $f$ be a monomial in $R$ such that $f\in (I^{t+1}:m)$. Thus, 
    \[
    fm=fxy_1=g\cdot\left(\prod_{j=1}^{t+1}m_{j}\right)
    \]
    for some monomial $g\in R$ and $m_{j}\in \G(I)$ for each $j\in [t+1]$. If \(m=m_{j}\) for some \(j\in[t+1]\), then \(f\) is divisible by the product of the remaining \(t\) generators \(m_{j}\). Hence, we obtain \(f\in I^t\). Therefore, we may assume that $m\neq m_{j}$ for each $j\in [t+1]$. Now, by the given hypothesis, $x\mid g$. Moreover, $y_1\mid g$ or $y_1\mid m_{j}$ for some $j\in [t+1]$. Since there is only one variable remaining $y_1$, we see that $f$ is divisible by the product of at least $t$ generators $m_{j}\in \G(I)$. Thus, $(I^{t+1}:m)\subseteq I^t$, as required.
\end{proof}
The following lemma essentially follows from \cite[cf. Lemma 4.2]{DHNT2021}.
\begin{lemma}\label{v symbolic power lower bound}
    Let $G$ be a graph without any isolated vertices. Then for each positive integer $k$, $\operatorname{indeg}(\NI_G^{(k)})\ge 2k$. Moreover, if $G$ contains a leaf, then  $\operatorname{indeg}(\NI_G^{(k)})=2k$.
\end{lemma}
Using the preceding two results, we are now ready to establish bounds for the \(\mathrm{v}\)-numbers of powers of closed neighborhood ideals of graphs with at least one leaf and no isolated vertices, and to determine their Waldschmidt constants.
\begin{theorem}
\label{thm:leaf-stability}
Let \(G\) be a graph with a leaf and no isolated vertices. Then for each positive integer $k$, we have
\begin{itemize}
    \item[(i)] $2k - 1 \le \mathrm{v}(\mathcal{N}_G^k)\le 2(k-1) + \mathrm{v}(\mathcal{N}_G)$.

    \item[(ii)] $2k - 1 \le\ \mathrm{v}(\mathcal{N}_G^{(k)}) \le 2(k-1) + \mathrm{v}(\mathcal{N}_G)$. 

    \item[(iii)] $\lim_{k \to \infty} \frac{\mathrm{v}(\mathcal{N}_G^k)}{k} = \lim_{k \to \infty} \frac{\mathrm{v}(\mathcal{N}_G^{(k)})}{k} = 2.$

    \item[(iv)] The Waldschmidt constant \(
\widehat{\alpha}(\mathcal{N}_G)=2.
\) 
\end{itemize}
\end{theorem}
\begin{proof}
Let $x$ be a leaf vertex of $G$ with $N_G(x)=\{y\}$. Then $g=xy\in\G(\NI_G)$.

\noindent
(i) The $k=1$ case directly follows from the definition. Hence, we can assume that $k\ge 2$. Observe that the minimal generators of $\NI_G^k$ has degree at least $2k$, and hence, by \cite[Lemma 3.1]{BMS2026}, $2k - 1 \le \mathrm{v}(\mathcal{N}_G^k)$. Now, by repeatedly applying \Cref{power colon lemma} with \(m=g\), we obtain $(\NI_G^k:g^{k-1})=\NI_G$. Choose a monomial \(f\) and a prime ideal \(\mathfrak{p} \in \operatorname{Ass}(\mathcal{N}_G)\) such that
\(
(\mathcal{N}_G : f) = \mathfrak{p}\) and \(\deg f = \mathrm{v}(\mathcal{N}_G).
\) Then for every $k\ge 2$,
\[
(\mathcal{N}_G^k : g^{k-1} f) = ((\mathcal{N}_G^k : g^{k-1}) : f) = (\mathcal{N}_G : f) = \mathfrak{p}.
\]
Hence,
\[
2k - 1 \le \mathrm{v}(\mathcal{N}_G^k)\le 2(k-1) + \mathrm{v}(\mathcal{N}_G).
\]

\noindent
(ii) As before, the case $k=1$ directly follows from the definition. Hence, we can assume that $k\ge 2$. Moreover, in view of \Cref{v symbolic power lower bound}, it is enough to show that $\mathrm{v}(\mathcal{N}_G^{(k)}) \le 2(k-1) + \mathrm{v}(\mathcal{N}_G)$. Let $C$ be a minimal dominating set of $G$. We first show that for each integer $k\ge 2$, $(P_C^k:g)=P_C^{k-1}$. Indeed, $C$ contains either $x$ or $y$, but not both. If $C=\{x,z_1,\ldots,z_l\}$, then $z_i\neq y$ for each $i\in [l]$, and the minimal generators of $P_C^k$ are the monomials $x^{\delta}\left(\prod_{i=1}^lz_i^{\partial_i}\right)$, where $\delta,\partial_1,\ldots,\partial_l$ are non-negative integers and $\delta+\sum_{i=1}^l\partial_i=k$. Thus, 

\[
\frac{\mathrm{lcm}(x^{\delta}\left(\prod_{i=1}^lz_i^{\partial_i}\right),g)}{g}=x^{\delta-1}\left(\prod_{i=1}^lz_i^{\partial_i}\right)
\]
Hence, $(P_C^k:g)=P_C^{k-1}$ if $x\in C$. Similarly, we can show $(P_C^k:g)=P_C^{k-1}$ if $y\in C$. Therefore,
\[
(\mathcal{N}_G^{(k)} : g) = \left( \bigcap_{C \in \mathcal{M}(G)} P_C^k : g \right)
= \bigcap_{C \in \mathcal{M}(G)} (P_C^k : g)
= \bigcap_{C \in \mathcal{M}(G)} P_C^{k-1}
= \mathcal{N}_G^{(k-1)}.
\]
Iterating the process, we obtain \((\mathcal{N}_G^{(k)} : g^{k-1}) = \mathcal{N}_G\). As before, choose a monomial \(f\) and a prime ideal \(\mathfrak{p} \in \operatorname{Ass}(\mathcal{N}_G)\) such that
\(
(\mathcal{N}_G : f) = \mathfrak{p}\) and \(\deg f = \mathrm{v}(\mathcal{N}_G).
\) Then for every $k\ge 2$,
\[
(\mathcal{N}_G^{(k)} : g^{k-1} f) = ((\mathcal{N}_G^{(k)} : g^{k-1}) : f) = (\mathcal{N}_G : f) = \mathfrak{p}.
\]
Thus, \(\mathrm{v}(\mathcal{N}_G^{(k)}) \le 2(k-1) + \mathrm{v}(\mathcal{N}_G)\). 

\noindent
(iii) is immediate from (i) and (ii), and 
(iv) Follows from \cite[Corollary 3.6]{KNS2025} and \cite[Theorem 3.2]{HerzogHibiTrung2007}.
\end{proof}
The following example shows that the two quantities
\(
\lim_{k\to\infty}\frac{\mathrm{v}(\mathcal{N}_G^k)}{k}\)
and \(
\lim_{k\to\infty}\frac{\mathrm{v}(\mathcal{N}_G^{(k)})}{k}
\) may not be equal
when we consider a graph \(G\) with no leaves.

\begin{example}\label{asymptoticvnumber}
Let \(G\) be the cycle \(C_4\). Then
\[
\lim_{k\to\infty}\frac{\mathrm{v}(\mathcal{N}_G^k)}{k}=3
\quad\text{and}\quad
\lim_{k\to\infty}\frac{\mathrm{v}(\mathcal{N}_G^{(k)})}{k}=2.
\]
\begin{proof}
Note that $\NI_G=(x_1x_2x_3, x_2x_3x_4, x_1x_3x_4,x_1x_2x_4)$. By \cite[Lemma 3.1]{BMS2026}, we have
\(
\mathrm{v}(\mathcal{N}_G^k)\ge k\operatorname{indeg}(\mathcal{N}_G)-1=3k-1.
\)
We proceed to show that $\mathrm{v}(\mathcal{N}_G^k)\le 3k-1$ for each $k\ge 1$. Let us take $f_k=x_1^kx_2^{k-1}x_3^{k-1}x_4$ for each $k\ge 1$. Observe that $(\NI_G:f_1)=(x_2,x_3)$, and thus $\mathrm{v}(\mathcal{N}_G)\le 2$. Moreover, for each $k\ge 2$, one can observe that \(
(\mathcal{N}_G^k:f_k)=(x_2,x_3,x_4).
\) Indeed, 
\begin{align*}
x_2f_k=(x_1&x_2x_3)^{k-1}(x_1x_2x_4),\quad x_3f_k=(x_1x_2x_3)^{k-1}(x_1x_3x_4),\\
&x_4f_k=(x_1x_2x_3)^{k-2}(x_1x_3x_4)(x_1x_2x_4).
\end{align*}
Thus, \(x_2f_k,x_3f_k,x_4f_k\in \mathcal{N}_G^k\). On the other hand, \(x_1^tf_k\notin I^k\) for every \(t\geq 0\), since \(\sum_{i=2}^4\deg_{x_1^tf_k}(x_i)=2k-1\), whereas \(\sum_{i=2}^4\deg_m(x_i)\geq 2k\) for every \(m\in\mathcal G(\NI_G^k)\), as each generator of \(\NI_G\) involves at least two of the variables \(x_2,x_3,x_4\). Thus, $\V(\NI_G^k)=3k-1$, and hence, $\lim_{k\to\infty}\frac{\mathrm{v}(\mathcal{N}_G^k)}{k}=3$.

Next, we show that $\mathrm{v}\bigl(\mathcal{N}_G^{(k)}\bigr)
=
k-1+2\left\lceil\frac{k+1}{2}\right\rceil$. Note that \(
\mathcal{N}_G=\bigcap_{1\le i<j\le 4}P_{ij},
\) where \(
P_{ij}=(x_i,x_j)\). Thus, \(
\mathcal{N}_G=\bigcap_{i<j}P_{ij}.
\) Without loss of generality, let \(f=x_1^{a_1}\cdots x_4^{a_4}\in R\)
be such that
\(
\deg f=\mathrm{v}\bigl(\mathcal{N}_G^{(k)}\bigr)
\)
and
\(
\bigl(\mathcal{N}_G^{(k)}:f\bigr)=(x_1,x_2).
\) Then by \cite[Lemma 2.3]{CHJV2026},
\(
a_1+a_2=k-1\) and \(a_i+a_j\ge k\)
for  each \((i,j)\neq(1,2).
\)
Hence,
\(
a_3\ge\max\{k-a_1,k-a_2\}=k-\min\{a_1,a_2\},
\)
and similarly,
\(
a_4\ge k-\min\{a_1,a_2\}.
\)
Moreover,
\(
\min\{a_1,a_2\}\le
\left\lfloor\frac{k-1}{2}\right\rfloor,
\)
and thus,
\(
a_3,a_4\ge
\left\lceil\frac{k+1}{2}\right\rceil.
\) Therefore, $\mathrm{v}\bigl(\mathcal{N}_G^{(k)}\bigr)
\ge
k-1+2\left\lceil\frac{k+1}{2}\right\rceil$. On the other hand, if we take \[
f=x_1^{\lfloor\frac{k-1}{2}\rfloor}
x_2^{\lceil\frac{k-1}{2}\rceil}
x_3^{\lceil\frac{k+1}{2}\rceil}
x_4^{\lceil\frac{k+1}{2}\rceil},
\]
then it is easy to see that \(
\deg_{x_1}(f)+\deg_{x_2}(f)=k-1\) and \(\deg_{x_i}(f)+\deg_{x_j}(f)\ge k\) for  each \((i,j)\neq(1,2).
\) Thus by applying \cite[Lemma 2.3]{CHJV2026} once again we obtain 
\[
\mathrm{v}\bigl(\mathcal{N}_G^{(k)}\bigr)
=\left\lfloor\frac{k-1}{2}\right\rfloor+\left\lceil\frac{k-1}{2}\right\rceil+2\left\lceil\frac{k+1}{2}\right\rceil=
k-1+2\left\lceil\frac{k+1}{2}\right\rceil.
\]
Consequently, $\lim_{k\to\infty}
\frac{\mathrm{v}\bigl(\mathcal{N}_G^{(k)}\bigr)}{k}=2$, as required.
\end{proof}
\color{black}
\end{example}
The following theorem establishes lower and upper bounds for the \(\mathrm{v}\)-numbers of both ordinary and symbolic powers of the closed neighborhood ideal of a connected simple graph.
\begin{theorem}
\label{thm:v-stability}
Let \(\mathcal{N}_G\) be the closed neighborhood ideal of a connected graph \(G\). Then
\begin{itemize}
    \item[(i)] $\operatorname{indeg}(\mathcal{N}_G^{k}) - 1 \le \mathrm{v}(\mathcal{N}_G^k) \le \mathrm{v}(\mathcal{N}_G) + (k-1)\min\{\mathrm{v}(\mathcal{N}_G) + 1,\ \Delta(G) + 1\},$

    \item[(ii)] $\operatorname{indeg}(\mathcal{N}_G^{(k)}) - 1 \le \mathrm{v}(\mathcal{N}_G^{(k)})\le \mathrm{v}(\mathcal{N}_G) + (k-1)\min\{\mathrm{v}(\mathcal{N}_G) + 1,\ \Delta(G) + 1\}$ 
\end{itemize}
where \(\Delta(G)\) denotes the maximum degree of a vertex in \(G\).

\end{theorem}
\begin{proof}
The lower bound in both (i) and (ii) directly follows from \cite[Lemma 3.1]{BMS2026}.

For the upper bound related to the ordinary powers, we consider a minimal dominating set $D$ and some $U\subseteq P_N(D)$ such that $U$ dominates $D$ and $\mathrm{v}(\mathcal{N}_G) = |N[U] \setminus D|$. Then \((\mathcal{N}_G : f) = P_D\), where $f = \mathbf{x}_{N[U] \setminus D}$. Now, choose some arbitrary element $u\in U$. Then \(N[u] \cap D = \{d\}\), and if \(q = \mathbf{x}_{N[u]}\), then \(q \in \mathcal{N}_G\). For each $k\ge 1$, define $F_k=q^{k-1}f$. We proceed to show that \((\mathcal{N}_G^k : F_k) = P_D\). Indeed, since $U\subseteq P_N(D)$ dominates $D$, for every $y\in D$, there exists some $u_y\in U$ such that $N[u_y]\cap D=\{y\}$. Thus, $yf=y\mathbf x_{N[U]\setminus D} \in\NI_G$. Therefore, $yF_k\in\NI_G^k$ and thus, $P_D\subseteq (\mathcal{N}_G^k : F_k)$. On the other hand, $(\mathcal{N}_G^k : F_k)\subseteq (P_D^k:F_k)$. Note that the ideal $P_D^k$ is generated by the monomials $\{\prod_{x_i\in D}x_i^{\alpha_i}\mid \alpha_i\ge 0,\sum \alpha_i=k\}$. Moreover, $F_k=q^{k-1}f$, where $|\supp(f)\cap D|=0$ and $|\supp(q)\cap D|=1$. Thus, $(P_D^k:F_k)\subseteq P_D$. Consequently, \((\mathcal{N}_G^k : F_k) = P_D\), as desired. Note that $\deg(q)\le \deg(f)+1$. Therefore,
\begin{align*}
    \V(\NI_G^k)&\le \deg(F_k)\\
    &=\deg(f)+(k-1)\deg(q)\\
    &\le\V(\NI_G)+ (k-1)\min\{\mathrm{v}(\mathcal{N}_G) + 1,\ \Delta(G) + 1\}.
\end{align*}
It follows from the definition that \(\mathcal{N}_G^k \subseteq \mathcal{N}_G^{(k)} \subseteq P_D^k\). By the above observation $(P_D^k:F_k)\subseteq P_D$ and  \((\mathcal{N}_G^k : F_k) = P_D\). Hence, \((\mathcal{N}_G^{(k)} : F_k) = P_D\). Thus, as observed above, we obtain the following:
\[
\V(\NI_G^{(k)})\le\V(\NI_G)+ (k-1)\min\{\mathrm{v}(\mathcal{N}_G) + 1,\ \Delta(G) + 1\}.
\]
\end{proof}
\begin{remark} The upper bounds for
$\mathrm{v}(\mathcal{N}_G^{(k)})$ and
$\mathrm{v}(\mathcal{N}_G^k)$ obtained in \Cref{thm:v-stability}  are sharp. Indeed, taking $G=C_4$, we see from \Cref{asymptoticvnumber} that $\mathrm{v}(\mathcal{N}_G)=\Delta(G)=2$, $\mathrm{v}(\mathcal{N}_G^k)=3k-1$, and $\mathrm{v}(\mathcal{N}_G^{(k)})
=k-1+2\left\lceil\frac{k+1}{2}\right\rceil$. Thus, for each $k\ge 1$, we have  
\[
\mathrm{v}(\mathcal{N}_G^k)
=
\mathrm{v}(\mathcal{N}_G)
+(k-1)\bigl(\mathrm{v}(\mathcal{N}_G)+1\bigr)
=
\mathrm{v}(\mathcal{N}_G)
+(k-1)\bigl(\Delta(G)+1\bigr).
\]
Moreover, for $k=2$, we have 
\[
\mathrm{v}(\mathcal{N}_G^{(2)})
=5
=
\mathrm{v}(\mathcal{N}_G)
+(2-1)\bigl(\mathrm{v}(\mathcal{N}_G)+1\bigr)
=
\mathrm{v}(\mathcal{N}_G)
+(2-1)\bigl(\Delta(G)+1\bigr).
\]
\end{remark}
In the last part of this section, we provide an explicit formula for the $\V$-number of all powers of the closed neighborhood ideal of a path graph. We begin with the following technical lemma.
\begin{lemma}\label{powersofpath}
Let $D$ be a minimal dominating set of $P_n$, where $n\geq 2$.
Then there exists a partition
$V(P_n)=\sqcup_{j=1}^sB_j$
into consecutive blocks, each containing two or three vertices,
such that both $D\cap B_j$ and $B_j\setminus D$ dominate the
induced path $P_n[B_j]$ for every $1\leq j\leq s$.
In particular, $s\geq\lceil n/3\rceil$, and for each
$1\leq j\leq s$, the set
\(
D_j=(D\setminus B_j)\cup(B_j\setminus D)
\)
is a dominating set of $P_n$.
\end{lemma}
\begin{proof}
We proceed to prove the first statement by induction on $n$. If $n=2$, then every minimal dominating set consists of exactly one endpoint of $P_2$. In this case, we take the entire path $P_2$ as one block, i.e., $V(P_2)=B_1$. If $n=3$, then the minimal dominating sets are $\{x_2\}$ and $\{x_1,x_3\}$. In this case also, we take the entire path $P_3$ as one block, i.e., $V(P_3)=B_1$. 

Now suppose that $n\geq4$ and that the assertion holds for paths with fewer than $n$ vertices. We divide the remainder of the proof into the following two cases.

\textbf{Case 1:} $D\cap\{x_3,x_4\}\neq\varnothing$. In this case, we take $B_1=\{x_1,x_2\}$. Note that $D\cap B_1$ consists of exactly one vertex since $D$ is a minimal dominating set. Thus, both $D\cap B_1$ and $B_1\setminus D$ dominate the induced path $P_n[B_1]$. Now, take $D'=D\cap\{x_3,\ldots,x_n\}$. Since $D\cap\{x_3,x_4\}\neq\varnothing$, we can observe that the set $D'$ dominates the remaining path on the vertex set $V'=\{x_3,\ldots,x_n\}$. Moreover, if $D_1\subseteq D'$ is a minimal dominating set of this path, then $D_1\cap \{x_3,x_4\}\neq\emptyset$, and hence, $D_1\cup (D\cap B_1)$ is a dominating set of $P_n$. Therefore, we must have that $D'$ is a minimal dominating set of the induced path on the vertex set $V'$. Now, applying the induction hypothesis to the minimal dominating set $D'$ for the induced path on $V'$, we obtain a vertex partition $V'=\sqcup_{j=2}^s B_j$ into consecutive blocks, such that both $D'\cap B_j$ and $B_j\setminus D'$ dominate the
induced path on $V'$ for every $2\leq j\leq s$. Then it is easy to see that $V(P_n)=\sqcup_{j=1}^s B_j$ is a partition satisfying the required condition for \(D\).

\textbf{Case 2:} $D\cap\{x_3,x_4\}=\varnothing$. In this case, we first observe that $n\ge 5$. Since $D$ is a minimal dominating set, we must have $x_2,x_5\in D$ and $x_1\notin D$. Let us take $B_1=\{x_1,x_2,x_3\}$. Then $D\cap B_1=\{x_2\}$, $B_1\setminus D=\{x_1,x_3\}$, and both of them dominate the induced path $P_n[B_1]$. On the other hand, if we take $D'=D\cap V'$, where $V'=\{x_4,\ldots,x_n\}$, then $D'$ dominates the induced path on $V'$. Moreover, since $x_4\notin D'$, it is easy to see that $D'$ is a minimal dominating set of the induced path on $V'$. As before, applying the induction hypothesis on $D'$ and proceeding as in Case 1 above, we arrive at the desired conclusion.

Thus, in both cases, we obtain the required partition $V(P_n)=B_1\cup\cdots\cup B_s$. Since each block contains at most three vertices, we must have $n\leq3s$, and hence, $s\geq\lceil n/3\rceil$. Moreover, for each $1\leq j\leq s$, both $D\cap B_j$ and $B_j\setminus D$ dominate $P_n[B_j]$, while $D\cap B_i$ dominates $P_n[B_i]$ for every $i\neq j$. Consequently, $D_j=(D\setminus B_j)\cup(B_j\setminus D)$ is a dominating set of $P_n$ for each $j\in [s]$. This completes the proof.
\end{proof}
Nasernejad and Qureshi proved in \cite[Theorem~2.8]{NQ2024} that if $G$ is
a strongly chordal graph, then its closed neighborhood ideal $\mathcal{N}_G$
is normally torsion-free. In particular, this result applies to the path graphs. We combine this fact with \Cref{powersofpath} to obtain an explicit formula for the \(\mathrm{v}\)-number of powers of the closed neighborhood ideal of a path.
\begin{theorem}\label{thm:path-powers}
Let $P_n$ be a path graph on $n\geq 2$ vertices. Then
\[
\mathrm{v}(\mathcal{N}_{P_n}^{(k)})=\mathrm{v}(\mathcal{N}_{P_n}^k)
=2(k-1)+\left\lceil\frac{n}{3}\right\rceil
\]
for every integer $k\geq 1$.
\end{theorem}
\begin{proof}
Since $\mathcal{N}_{P_n}$ is normally torsion-free, we have $\mathcal{N}_{P_n}^k=\mathcal{N}_{P_n}^{(k)}$. Let $f$ be a monomial of degree $\mathrm{v}(\mathcal{N}_{P_n}^k)$ such that $(\mathcal{N}_{P_n}^k:f)=P_D$, where $D$ is a minimal dominating set of $P_n$. Then, by \cite[Lemma~2.3]{CHJV2026}, we have $\deg_D(f)=k-1$. Now, by \Cref{powersofpath}, we have a partition
$V(P_n)=\sqcup_{j=1}^sB_j$
into consecutive blocks, each containing at most three vertices,
such that both $D\cap B_j$ and $B_j\setminus D$ dominate the
induced path $P_n[B_j]$ for every $1\leq j\leq s$.
In particular, $s\geq\lceil n/3\rceil$, and for each
$1\leq j\leq s$, the set
\(
D_j=(D\setminus B_j)\cup(B_j\setminus D)
\)
is a dominating set of $P_n$. Choose a minimal dominating set $E_j\subseteq D_j$. Since $D\cap B_j\neq\varnothing$, and all vertices of $D\cap B_j$ are omitted from $D_j$, we have that $E_j\neq D$. Thus, by \cite[Lemma~2.3]{CHJV2026}, we obtain
\(
\deg_{D_j}(f)\geq\deg_{E_j}(f)\geq k.
\)
On the other hand,
\[
\begin{aligned}
\deg_{D_j}(f)
=\deg_D(f)-\deg_{D\cap B_j}(f)+\deg_{B_j\setminus D}(f)=k-1-\deg_{D\cap B_j}(f)+\deg_{B_j\setminus D}(f).
\end{aligned}
\]
Consequently, $\deg_{B_j\setminus D}(f)\geq\deg_{D\cap B_j}(f)+1$ for every $1\leq j\leq s$. Since $B_1,\ldots,B_s$ form a partition of $V(P_n)$, we have
\[
\begin{aligned}
\deg_{V(P_n)\setminus D}(f)=\sum_{j=1}^s\deg_{B_j\setminus D}(f)\geq\sum_{j=1}^s\deg_{D\cap B_j}(f)+s=\deg_D(f)+s=k-1+s.
\end{aligned}
\]
Therefore,
\[
\begin{aligned}
\mathrm{v}(\mathcal{N}_{P_n}^k)=\deg f=\deg_D(f)+\deg_{V(P_n)\setminus D}(f)\geq 2(k-1)+s
\geq 2(k-1)+\left\lceil\frac{n}{3}\right\rceil.
\end{aligned}
\]
Conversely, by \Cref{thm:leaf-stability} and \cite[Theorem~5.1]{JLSS2026}, we have $\mathrm{v}(\mathcal{N}_{P_n}^k)\leq 2(k-1)+\lceil n/3\rceil$. Hence, $\mathrm{v}(\mathcal{N}_{P_n}^k)=2(k-1)+\left\lceil\frac{n}{3}\right\rceil$ for each $k\ge 1$, and this completes the proof.
\end{proof}

\section{Regularity of the ideal and its comparison with $\V$-numbers}\label{section 4}

This section is devoted to establishing bounds and deriving combinatorial formulas for the regularity of closed neighborhood ideals of various classes of graphs. As a consequence, we show that the \(\mathrm{v}\)-number of each such ideal is bounded above by the regularity of the corresponding quotient ring. Our first main result in this section establishes an upper bound for the regularity of closed neighborhood ideals of unicyclic graphs in terms of their vertex cover numbers, which, in turn, yields an upper bound in terms of the matching numbers of the graphs. We begin with the following observation.
\begin{lemma}\label{unicyclic}
Let \(G\) be a unicyclic graph that is not a cycle, and let \(C\) be its unique cycle. Choose a leaf \(x\) whose distance from \(C\) maximum, and let \(y\) be the unique neighbor of \(x\). Let \(L = \{x_1, \dots, x_t\}\) be the set of all leaf neighbors of \(y\), where \(x = x_1\). Define
\(
G_1 = G \setminus (L \cup \{y\})\) and \(G_2 = G \setminus L.
\) Then,
\[
(\mathcal{N}_G : y) = (x_1, \dots, x_t) + \mathcal{N}_{G_1}\quad \text{ and }\quad(\mathcal{N}_G, y) = (\mathcal{N}_{G_2}, y).
\]
\end{lemma}
\begin{proof}
We have
\(
\mathcal{N}_G = (m_{v,G} : v \in V(G)).
\) Since \(x_i\) is a leaf adjacent to \(y\), we have
\(
m_{x_i,G} = x_i y\) for all  $i\in [t]$, and hence, \(x_i \in (\mathcal{N}_G : y)\) for all \(i\in [t]\). Moreover, for each $z\in V(G_1)=V(G)\setminus\{y,x_1,\ldots,x_t\}$
\[
y\,m_{z,G_1}=\begin{cases}
    m_{z,G}&\text{ if }z\in V(G_1)\cap N_G(y),\\
    y\,m_{z,G}&\text{ if }z\in V(G_1)\setminus N_G(y).
\end{cases}
\]
Thus, $m_{z,G_1}\in (\mathcal{N}_G : y)$. Since $m_{y,G}\notin \G(\NI_G)$, it follows that $(x_1, \dots, x_t) + \mathcal{N}_{G_1}= (\mathcal{N}_G : y)$.

For the equality $(\mathcal{N}_G, y) = (\mathcal{N}_{G_2}, y)$, it suffices to notice that $m_{v,G}=m_{v,G_2}$ for each $v\in V(G)\setminus N_G[y]$.
\end{proof}
We are now ready to establish the aforementioned bounds.
\begin{theorem}\label{reg unicyclic}
Let $G$ be a unicyclic graph with unique cycle $C_n$.
Then
\[
\operatorname{reg}(R/\mathcal{N}_G)=
\begin{cases}
a(G), & \text{if } n\equiv 1\pmod{4},\\
\tau(G), & \text{otherwise}.
\end{cases}
\]
In particular, $a(G)\leq \operatorname{reg}(R/\mathcal{N}_G)\leq a(G)+1$.
\end{theorem}
\begin{proof}
Our first observation is that if \(G = C_n\), then by \cite[cf. Chapter 8, Page 189]{ChartrandZhang2005}, we have $a(C_n)=\lfloor\frac{n}{2}\rfloor$ and $\tau(C_n)=\lceil\frac{n}{2}\rceil$. Thus, using \cite[Corollary~5.5]{AlilooeeFaridi15}, we have
\[
\operatorname{reg}(R/\mathcal{N}_{C_n})=
\begin{cases}
a(C_n), & \text{if } n\equiv 1\pmod{4},\\
\tau(C_n), & \text{otherwise}.
\end{cases}
\]
For the remainder of the proof, if $G$ is not a cycle, then we fix a leaf $x$ at maximum distance from $C$. Let $y$ be its unique neighbor, and let $L = \{x_1, \dots, x_t\}$ be the set of all leaf neighbors of $y$ (in particular, $x=x_i$ for some $i\in [t]$). Define
$G_1 = G \setminus (L \cup \{y\})$ and $G_2 = G \setminus L$. Observe that either $y\in V(C_n)$ or $y$ has at most one non-leaf neighbor.

\noindent
{\bf Claim 1 :} $a(G)=a(G_1)+1$ and $\tau(G)=\tau(G_1)+1$.

\noindent
{\bf Proof of Claim 1 :} Let $M_1$ be a matching of $G_1$ such that $|M_1|=a(G_1)$. Since $x,y\notin V(G_1)$, we see that $M_1\cup\{\{x,y\}\}$ is a matching of $G$, and hence, $a(G)\ge a(G_1)+1$. Next, let $M$ be a maximum matching of $G$ such that $a(G)=|M|$. It is easy to see that there exists exactly one edge $e\in M$ such that $y \in e$. Moreover, $M\setminus\{e\}$ is a matching of $G_1$. Hence, $a(G)\le a(G_1)+1$. Consequently, $a(G)=a(G_1)+1$.

Let $W_1$ be a vertex cover of $G_1$ such that $\tau(G_1)=|W_1|$. Since $G_1=G\setminus (L\cup\{y\})$, we have that $W_1\cup\{y\}$ is a vertex cover of $G$, and hence, $\tau(G)\le \tau(G_1)+1$. On the other hand, if $W$ is a vertex cover of $G$ such that $|W|=\tau(G)$, then $|W\cap \{x,y\}|=1$ since $\{x,y\}\in E(G)$ and $x$ is a leaf vertex. Moreover, $W\cap V(G_1)$ is a vertex cover of $G_1$. Thus, $\tau(G_1)+1\le |W\cap V(G_1)|+1= |W|-1+1=\tau(G)$. Therefore, $\tau(G)=\tau(G_1)+1$. \qed

\noindent
{\bf Claim 2 :} $\operatorname{reg}(R/\mathcal{N}_G) \le \tau(G)$.

\noindent
{\bf Proof of Claim 2 :} We prove the inequality by induction on $|V(G)|$. It is easy to see from the above discussion that $\operatorname{reg}(R/\mathcal{N}_{C_n}) \le \tau(C_n)$. Thus, we may assume that $G$ is not a cycle. Then by \Cref{unicyclic} and \Cref{lem:regularity-colon} (ii), we have 
\[
\mathrm{reg}(R/(\NI_G:y))=\mathrm{reg}(R/(\NI_{G_1}+(x_1,\ldots,x_t)))\le \mathrm{reg}(R/\NI_{G_1}).
\]
Note that if \(y \notin V(C_n)\), then $G_1$ is a unicyclic graph with $|V(G_1)|<|V(G)|$. On the other hand, if $y\in V(C_n)$, then $G_1$ is a tree. Thus, using the induction hypothesis and \cite[Theorem~3.2]{MS26}, we obtain $\mathrm{reg}(R/\NI_{G_1})= \tau(G_1)$ and consequently,
\begin{align}\label{eq32145}
    \mathrm{reg}(R/(\NI_G:y))\le \tau(G_1).
\end{align} Next, by \Cref{unicyclic} and \Cref{lem:regularity-colon} (ii), we obtain,
\[
\mathrm{reg}(R/(\NI_G,y))=\mathrm{reg}(R/(\NI_{G_2},y))\le \mathrm{reg}(R/\NI_{G_2}).
\]
Observe that $G_2$ is a unicyclic graph with $|V(G_2)|<|V(G)|$. Therefore, by the induction hypothesis we have $\mathrm{reg}(R/\NI_{G_2})\le \tau(G_2)$, and hence, 
\begin{align}\label{eq3211444}
    \mathrm{reg}(R/(\NI_G,y))\le \tau(G_2).
\end{align} 
We proceed to show that $\tau(G_2)\le \tau(G)$. Indeed, if $W$ is a vertex cover of $G$ such that $|W|=\tau(G)$, then $W\cap V(G_2)$ is a vertex cover of $G_2$, and hence $\tau(G_2)\le |W\cap V(G_2)|\le \tau(G)$, as required. Thus, from \Cref{eq3211444}, we have $\mathrm{reg}(R/(\NI_G,y))\le \tau(G)$. Moreover, using Claim 1 and \Cref{eq32145}, we get $\mathrm{reg}(R/(\NI_G:y))\le \tau(G)-1$. Finally, applying \Cref{lem:regularity-colon}(i), we conclude that
$\operatorname{reg}(R/\mathcal{N}_G)\leq \tau(G)$. \qed

\noindent
{\bf Claim 3 :} $\reg(R/\NI_G)\ge \reg(R/\NI_{G_1})+1$.

\noindent
{\bf Proof of Claim 3 :} Let $J=(m_{v,G}\mid v\in V(G)\setminus \{x,y\})$. Then, $\NI_G=J+(xy)$ and $x\notin\supp(m_{v,G})$ for each $v\in (V(G)\setminus\{x,y\})$. Moreover, $(J:xy)=(J:y)$. Therefore, by \cite[Theorem 2.4]{Sharifan18}, we have
\begin{align}\label{eqab12}
    \reg(R/\NI_G)=\max\{\reg(R/J),\reg(R/(J:y))+1\}.
\end{align}
Now, from the proof of \Cref{unicyclic} it follows that $(J:y)=\NI_{G_1}+(x_2,\ldots,x_t)$. Since the ideals $\NI_{G_1}$ and $(x_2,\ldots,x_t)$ are in disjoint support, applying \cite[Lemma 2.2]{CJRS2025}, we get $\reg(R/(J:y))=\reg(R/\NI_{G_1})$. Consequently, from \Cref{eqab12} we obtain $\reg(R/\NI_G)\ge \reg(R/\NI_{G_1})+1$, as required. \qed

Now, we are ready to prove the formula for $\reg(R/\NI_G)$. By \cite[Theorem 1.2]{CJRS2025} and Claim 2 above, we have $a(G)\le \reg(R/\NI_G)\le \tau(G)$. If $n$ is even, then $G$ is bipartite. Hence,
by K\"onig's theorem \cite[Theorem~2.1.1]{Die25},
$a(G)=\tau(G)$, and it follows that $\operatorname{reg}(R/\mathcal{N}_G)
=a(G)=\tau(G)$. Thus, it is enough to consider the case when $n$ is odd.

We proceed by induction on $|V(G)|$. Since the case $G=C_n$ has already been considered at the beginning of the proof, we may assume that $G\neq C_n$. Let $x$ and $y$ be as defined earlier. We consider the following two cases:

\noindent
{\bf Case 1 :} $n\equiv 1\pmod{4}$. As before, by \Cref{unicyclic} and \Cref{lem:regularity-colon} (ii), we have 
\begin{align}\label{eq654}
\mathrm{reg}(R/(\NI_G:y))=\mathrm{reg}(R/(\NI_{G_1}+(x_1,\ldots,x_t)))\le \mathrm{reg}(R/\NI_{G_1}).
\end{align}
and
\begin{align}\label{eq655}
\mathrm{reg}(R/(\NI_G,y))=\mathrm{reg}(R/(\NI_{G_2},y))\le \mathrm{reg}(R/\NI_{G_2}).
\end{align}
Now, observe that if $G_1$ is unicyclic, then by the induction hypothesis $\reg(R/\NI_{G_1})=a(G_1)$. Moreover, if $G_1$ is a tree, then by \cite[Theorem~3.2]{MS26} and K\"onig's theorem $\reg(R/\NI_{G_1})=a(G_1)$. Hence, in both cases, using Claim 1 above, we obtain $\reg(R/\NI_{G_1})+1=a(G_1)+1=a(G)$. On the other hand, since $G_2$ is a unicyclic graph, by the induction hypothesis, we get $\reg(R/\NI_{G_2})=a(G_2)$. Observe that every matching of $G_2$ is also a matching of $G$. Thus, $a(G_2)\le a(G)$, and hence, $\reg(R/\NI_{G_2})\le a(G)$. Thus, from \Cref{eq654}, \Cref{eq655}, \Cref{lem:regularity-colon}(i) and the discussion above, we obtain $\reg(R/\NI_G)\le a(G)$. Finally, combining with \cite[Theorem 1.2]{CJRS2025} we obtain $\reg(R/\NI_G)= a(G)$.

\noindent
{\bf Case 2 :} $n\equiv 3\pmod{4}$. As in Case 1, $G_1$ is either unicyclic or a tree. Thus, by the induction hypothesis, \cite[Theorem~3.2]{MS26}, and Claim~1, we obtain
$\operatorname{reg}(R/\mathcal{N}_{G_1})+1=\tau(G_1)+1=\tau(G)$. Therefore, by Claim 3 we get $\reg(R/\NI_G)\ge \tau(G)$. Finally, combining with Claim 2 we have $\reg(R/\NI_G)=\tau(G)$, as desired.

For the last assertion, recall that
$a(G)\leq \operatorname{reg}(R/\mathcal{N}_G)\leq \tau(G)$. Hence, it is
enough to show that $\tau(G)\leq a(G)+1$. Let $e$ be an edge of $C_n$. Then
$G\setminus e$ is a tree, and adding an endpoint of $e$ to a vertex cover of
$G\setminus e$ gives a vertex cover of $G$. Hence, by K\"onig's theorem,
\[
\tau(G)\leq \tau(G\setminus e)+1=a(G\setminus e)+1\leq a(G)+1.
\]

This concludes the proof of the theorem.
\end{proof}
\begin{example}
Let $G=C_7$, the cycle graph on $7$ vertices. A computation using
Macaulay2 yields
$\operatorname{reg}(R/\mathcal{N}_{C_7})=\tau(C_7)=4$ and $a(C_7)=3$.
In contrast, for the cycle graph $G=C_5$ on $5$ vertices, we have
$\operatorname{reg}(R/\mathcal{N}_{C_5})=a(C_5)=2$, whereas $\tau(C_5)=3$.
\end{example}

We now turn our attention to Cameron-Walker graphs and establish
combinatorial formulas for the regularity and projective dimension of
their closed neighborhood ideals. Since the induced matching number
of a Cameron-Walker graph coincides with its matching number, we
first derive these formulas for this class of graphs.
\begin{theorem}\label{thm:cameron-walker}
 Let $G$ be a graph such that $\nu(G)=a(G)$, where $\nu(G)$ and $a(G)$ are the induced matching number and matching number of $G$, respectively. Then
    \[
\reg(R/\NI_G)=\tau(G)\text{ and }\pd(R/\NI_G)=\alpha(G),
    \]
    where $\tau(G)$ and $\alpha(G)$ are the vertex cover number and independence number of $G$, respectively.
\end{theorem}
\begin{proof}
 By \cite[Theorem~3.6]{MS26}, it is enough to show that $\G(\NI_G)$ consists of independent set of generators.

   \noindent
   {\bf Case 1:} $G$ is connected. In this case, by \cite[Theorem 1]{CameronWalker2005} and \cite[Remark 0.1]{HibiHigashitaniKimuraOkeefe2015}, $G$ is one of the following:
\begin{itemize}
    \item a star;
    \item a star triangle;
    \item a finite graph consisting of a connected bipartite graph with vertex partition $[n] \sqcup [m]$ such that there is at least one leaf edge attached to each vertex $i \in [n]$ and that there may be possibly some pendant triangles attached to each vertex $j \in [m]$.
\end{itemize}
In all these cases we proceed to show that $\G(\NI_G)$ consists of independent set of generators. Indeed, if $G$ is a star graph with the edge set, say, $E(G)=\{\{x,y_i\}\mid i\in [t]\}$, then $\NI_G=(xy_1,\ldots,xy_t)$, where $xy_i=m_{y_i,G}$ for each $i\in [t]$, and $\{y_1,\ldots,y_t\}$ forms an independent set in $G$. Thus, $\G(\NI_G)$ consists of independent set of generators. Next, suppose $G$ is a star triangle with the edge set, say, $E(G)=\{\{x,y_{i1}\},\{x,y_{i2}\},\{y_{i1},y_{i2}\}\mid i\in [t]\}$. Then
\[
\NI_G=(xy_{i1}y_{i2}\mid i\in [t]).
\]
Note that $\{y_{11},\ldots,y_{t1}\}$ forms an independent set in $G$ and $m_{y_{i1},G}=xy_{i1}y_{i2}$ for each $i\in [t]$. Thus, in this case also $\G(\NI_G)$ consists of independent set of generators. Now, suppose that \(G\) is neither a star nor a star triangle. Then, by the only remaining possible case described above, there exists a connected bipartite graph, say $H$, with vertex partition $V(H)=U\bigsqcup V$, where $U=\{x_1,\ldots,x_n\}$ and $V=\{z_1,\ldots,z_m\}$. Suppose at least one leaf is attached to each $x_i$ and that some of the vertices \(z_i\) may have pendant triangles attached to them. For each $i\in [n]$, let $\{\{x_i,y_{ij}\}\mid j\in [t_i]\}$ denote the set of all leaf edges incident to \(x_i\), where \(t_i\) is a positive integer. On the other hand, if a pendant triangle $\A_{rs}$ is attached to \(z_r\) for some $r\in [m]$ and $s\in [u_r]$, where $u_r$ is a positive integer, say with vertices \(z_r,w_{rs1},w_{rs2}\), then its edge set is $\{\{z_r,w_{rs1}\},\{z_r,w_{rs2}\}, \{w_{rs1},w_{rs2}\}\}$. Observe that for each $i\in [n]$, $m_{y_{i1},G}\mid m_{x_i,G}$. Moreover, for each $r\in [m]$, if $z_r$ has a pendant triangle $\A_{rs}$ attached to it, then $m_{w_{rs1},G}\mid m_{z_r,G}$ and $m_{w_{rs1},G}=m_{w_{rs2},G}$. Furthermore, if $z_r$ does not have any pendant triangle attached to it, then $m_{z_r,G}$ is a minimal generator since $N_G(z_r)\subseteq U$ and each $x_i$ has at least one leaf edges attached to it. Thus,
\[
\begin{aligned}
\G(\NI_G) = \{  m_{y_{ij},G}, m_{z_b,G}, m_{w_{rs1},G} \mid 
& i \in [n], \, j \in [t_i],\,z_b \text{ has no pendant triangle}, \\
& \A_{rs} \text{ is a pendant triangle attached to some }z_r
\}.
\end{aligned}
\]
Note that the collection of vertices $y_{ij},z_b,w_{rs1}$ mentioned above forms an independent set. Thus, $\G(\NI_G)$ consists of independent set of generators.

\noindent
{\bf Case 2:} $G$ is disconnected. In this case, if $\mathcal{C}_1,\ldots,\mathcal{C}_m$ are connected components of $G$, then $\nu(\mathcal C_i)=a(\mathcal C_i)$, since $\nu(G)=\sum_{i=1}^m\nu(\mathcal C_i)$, $a(G)=\sum_{i=1}^ma(\mathcal C_i)$, and $a(\mathcal C_i)\ge \nu(\mathcal C_i)$  for each $i\in [m]$. Moreover, $\G(\NI_G)=\bigsqcup_{i=1}^m\G(\NI(\mathcal{C}_i))$, and hence, by Case 1, $\G(\NI_G)$ consists of independent set of generators.
\end{proof}
 If $G$ is a Cameron-Walker graph (cf. \cite{HibiHigashitaniKimuraOkeefe2015}), then $\nu(G)=a(G)$. Hence, using \Cref{thm:cameron-walker} we have the following corollary.
\begin{corollary}
    Let $G$ be a Cameron-Walker graph. Then 
      \[
\reg(R/\NI_G)=\tau(G)\text{ and }\pd(R/\NI_G)=\alpha(G),
    \]
    where $\tau(G)$ and $\alpha(G)$ are the vertex cover number and independence number of $G$, respectively.
\end{corollary}
We next extend our investigation to simplicial graphs and establish
combinatorial formulas for the regularity and projective dimension
of their closed neighborhood ideals.
\begin{theorem}\label{thm: simplicial graph}
    Let $G$ be a simplicial graph. Then
    \[
\reg(R/\NI_G)=\tau(G)\text{ and }\pd(R/\NI_G)=\alpha(G),
    \]
    where $\tau(G)$ and $\alpha(G)$ are the vertex cover number and independence number of $G$, respectively.
\end{theorem}
\begin{proof}
    Let $S=\{x\in V(G)\mid x\text{ is a simplicial vertex of }G\}$. We first show that $\NI_G=(m_{x,G}\mid x\in S)$. Indeed, if $y\in V(G)\setminus S$, then there exists some $x\in S$ such that $y\in N_G(x)$. Note that if $z\in N_G(x)\setminus \{y\}$, then $\{y,z\}\in E(G)$ since $x$ is a simplicial vertex. Hence, $N_G[x]\subseteq N_G[y]$ and consequently, $m_{x,G}\mid m_{y,G}$. Therefore, $\NI_G=(m_{x,G}\mid x\in S)$. Now, let \(S_1\) be a maximal independent subset of \(S\); that is, if \(S_1\subseteq S'\subseteq S\) and \(S_1,S'\) are independent sets in \(G\), then \(S'=S_1\). We show that $\G(\NI_G)=\{m_{x,G}\mid x\in S_1\}$. Indeed, if $w\in S\setminus S_1$, then there exists some $x\in S_1$ such that $\{w,x\}\in E(G[S])\subseteq E(G)$. Since both $x,w$ are simplicial vertices of $G$, we have that $m_{x,G}=m_{w,G}$, and consequently, $\G(\NI_G)=\{m_{x,G}\mid x\in S_1\}$.

    Thus, $\G(\NI_G)$ consists of independent set of generators. Hence, by \cite[Theorem~3.6]{MS26}, $\reg(R/\NI_G)=\tau(G)\text{ and }\pd(R/\NI_G)=\alpha(G)$.
\end{proof}

 The class of simplicial graphs include multi-whisker graphs \cite{MutaPournakiTerai2025}, multi-clique-whiskered
graphs \cite{MutaTerai2025}, and multi-clique-corona
graphs \cite{MutaTerai2026}. Thus, using \Cref{thm: simplicial graph} we obtain the following. 
\begin{corollary}
    If \(G\) is a whisker graph, a multi-whisker graph, a clique-whiskered graph, a multi-clique-whiskered graph, a clique corona graph, or a multi-clique-corona graph, then
\[
\reg(R/\NI_G)=\tau(G)\text{ and }\pd(R/\NI_G)=\alpha(G).
    \]
\end{corollary}
We now turn our attention to perfect graphs. Recall that a graph
is called perfect if, for every induced subgraph, its chromatic
number equals its clique number. Following the approach used in
the proof of \cite[Theorem 1.2]{CJRS2025}, we establish a lower
bound for the regularity of the closed neighborhood ideal of a
perfect graph in terms of its vertex cover number. As a
consequence, we obtain the same lower bound for co-chordal and
weakly chordal graphs.
\begin{theorem}\label{co-chordal weakly chordal}
Let $G$ is a perfect graph. Then
\[
\operatorname{reg}(R/\mathcal{N}_G) \geq \tau(G).
\]
\end{theorem}
\begin{proof}
  First, note that for any graph $G$, we have $\omega(G^c)=\chi(G)$. Since $G$ is perfect, its complement $G^c$ is also perfect
\cite[Theorem 5.5.4]{Die25}. Consequently,
$\chi(G^c)=\omega(G^c)=\alpha(G)$, where $\chi(G^c)$ and
$\omega(G^c)$ denote the chromatic number and clique number of
$G^c$, respectively, and $\alpha(G)$ denotes the independence
number of $G$. Now, proceeding as in the proof of \cite[Theorem 1.2]{CJRS2025}, we have 
\[
\reg(R/\NI_G)\ge n-\chi(G^c)=n-\alpha(G)=\tau(G),
\]
where $\NI_G$ is the Stanley-Reisner ideal of the dominance complex of $G$. This completes the proof of the theorem. 
\end{proof}
\begin{corollary}
    If $G$ is a weakly chordal graph, then
$\operatorname{reg}(R/\mathcal{N}_G) \geq \tau(G)$.
\end{corollary}
\begin{proof}
    By \cite[Theorem 5.5.3]{Die25}, if $G$ is a weakly chordal graph, then $G^c$ is a perfect graph. Hence, the result follows from \Cref{co-chordal weakly chordal} above.
\end{proof}
\begin{remark}
In \cite[Theorem~3.2]{MS26}, Moradi and Sharifan proved
that $\operatorname{reg}(R/\mathcal N_G)=\tau(G)$ for every
chordal graph $G$. Motivated by their result, one may ask
whether the equality
\(
\operatorname{reg}(R/\mathcal N_G)=\tau(G)
\)
also holds for weakly chordal graphs.
The following example shows that this is not true in general. Let $G=K_{2,m}$ be the complete bipartite graph, where $m\geq 3$.
Since $G^c=K_2\sqcup K_m$ is chordal, $G$ is co-chordal and hence
weakly chordal. By \cite[Theorem~2.10(ix)]{SM20}, we have
\(
\operatorname{reg}(R/\mathcal N_G)=m.
\)
On the other hand, $\tau(G)=2$. Consequently,
\(
\operatorname{reg}(R/\mathcal N_G)-\tau(G)=m-2.
\)
\end{remark}
We next consider codismantlable graphs and establish a lower
bound for the regularity of their closed neighborhood ideals
in terms of the vertex cover number of the graph. To prove this
result, we first establish a nonvanishing result for certain
Betti numbers. The following observation, which follows directly
from the classical Hochster's formula, will be useful in the
proof of our main theorem.
\begin{lemma}\label{lem:squarefree-betti-vanishing}
  Let $I \subseteq R =\mathbb K[x_1,\ldots,x_n]$ be a squarefree monomial such that $\G(I)=\{m_1,\ldots,m_r\}$. Let $s$ be the maximum positive integer in $[n]$ such that $x_s\in \supp(m_i)$ for some $i\in [r]$. Then 
\[
\beta_{i,j}^{R}(R/I)=0
\qquad
\text{for all } i\geq 0 \text{ and } j>s.
\] 
\end{lemma}
\begin{proof}
Let $\Delta$ be the Stanley-Reisner complex of $I$. Then, for $i\geq 0$, the Betti numbers $\beta_{i,j}$ of $R/I$ are given by the Hochster's formula \cite{Hochster1977}: 
\begin{align}\label{eq:13}
\beta_{i,j}(R/I)
=
\sum_{\substack{W\subseteq V\\ |W|=j}}
\dim_{\mathbb K} \widetilde{H}_{j-i-1}(\Delta_W;\mathbb K),
\end{align}
where $\Delta_{W}$ denotes the induced subcomplex of $\Delta$ on the vertex set $W$, and $\widetilde{H}_{t}(\Delta_W;\mathbb K)$ denotes the $t^{\text{th}}$ reduced homology of $\Delta_W$ with coefficients in the field $\mathbb K$. By the given hypothesis, for each $s<i\le n$, $\{x_i\}\in \Delta$,  and if $F\in \Delta$, then $F\cup\{x_i\}\in \Delta$ for each face $F$ of $\Delta$. Hence, from \Cref{eq:13} it follows that $
\beta_{i,j}^{R}(R/I)=0$ for all $ i\geq 0$ and $j>s$.
\end{proof}
The notion of a codismantlable graph was introduced by
Biyiko\u{g}lu and Civan in \cite{BC2014}. These graphs are defined
as follows.
\begin{definition}\label{def:codominated-vertex}
A vertex $x\in V(G)$ is called \emph{codominated} if there exists
a vertex $y\in V(G)\setminus\{x\}$ such that \(
N_G[y]\subseteq N_G[x].
\)
\end{definition}
\begin{definition}\label{def:codismantlable}
Let $G$ and $H$ be two graphs. We say that $G$ is
\emph{codismantlable to} $H$ if there exist graphs
$G_0,G_1,\ldots,G_{t+1}$ such that
$G\cong G_0$, $H\cong G_{t+1}$, and
\(
G_{i+1}=G_i\setminus x_i\) for each $0\leq i\leq t$,
where $x_i$ is a codominated vertex of $G_i$. A graph $G$ is called \emph{codismantlable} if either it is
an edgeless graph or it is codismantlable to an edgeless graph.
\end{definition}
We have the following lower bound for the regularity of closed
neighborhood ideals of codismantlable graphs.
\begin{theorem}\label{thm:codismantlable-regularity}
Let $G$ be a codismantlable graph. Then
\[
\operatorname{reg}(R/\mathcal{N}_G)\geq \tau(G).
\]
\end{theorem}

\begin{proof}
If $G$ is edgeless, then
$\mathcal{N}_G=(x:x\in V(G))$, and hence,
\(
\operatorname{reg}(R/\mathcal{N}_G)=0=\tau(G).
\)
Assume that $G$ is not edgeless, and let $x$ be a codominated vertex of $G$.
Choose $y\in V(G)\setminus\{x\}$ such that
\(
N_G[y]\subseteq N_G[x].
\)
Take
\(
H=G\setminus x\) and $ S=\mathbb K[V(H)]$. Then $ R=S[x]$.

\medskip
\noindent\textbf{Claim:}
$\alpha(H)=\alpha(G)$.

\noindent
{\bf Proof of Claim:} Since $H$ is an induced subgraph of $G$, we have
$\alpha(H)\leq\alpha(G)$. To prove the reverse inequality, we take an independent set $A\subseteq V(G)$ such that $|A|=\alpha(G)$. If $x\notin A$, then we clearly have $A$ as an independent set of $H$ so that $\alpha(H)\ge \alpha(G)$. Now, if $x\in A$, then $N_G[y]\cap A=\emptyset$ since $N_G[y]\subseteq N_G[x]$. Hence, $(A\setminus\{x\})\cup\{y\}$ is an independent set of $H$. Consequently, $\alpha(H)\ge \alpha(G)$, as desired. \qed

Note that $m_{x,G}\notin \G(\NI_G)$ since $N_G[y]\subseteq N_G[x]$. Moreover, for each $z\in V(G)\setminus\{x\}$, we have 
\[\frac{\lcm(m_{z,G},x)}{x}=\prod_{w\in N_G[z]\setminus \{x\}}w=m_{H,z}.
\]Thus, $(\NI_G:x)=\NI_{H}$, and hence, \(R/(\mathcal{N}_G:x)\cong (S/\mathcal{N}_H)[x]\). On the other hand, $m_{x,G}\notin \G(\NI_G)$ implies that \(
(\mathcal{N}_G,x)
\)
is a squarefree monomial ideal whose minimal generators involve only
the \(n-1\) variables in $R$. Consider the following graded short exact sequence of $R$-modules.
\[
0\longrightarrow R/(\mathcal{N}_G:x)(-1)
\xrightarrow{\;\cdot x\;}
R/\mathcal{N}_G
\longrightarrow R/(\mathcal{N}_G,x)
\longrightarrow 0.
\]
Applying \(\operatorname{Tor}^{R}(-,\K)\) and taking internal
degree \(n\), we obtain the following long exact sequence.
\begin{align}\label{eq:14}
\begin{aligned}
\cdots
&\longrightarrow
\operatorname{Tor}_{i+1}^{R}(R/(\mathcal{N}_G,x),\K)_n
\longrightarrow
\operatorname{Tor}_{i}^{R}(R/(\mathcal{N}_G:x),\K)_{n-1}\\
&\longrightarrow
\operatorname{Tor}_{i}^{R}(R/\mathcal{N}_G,\K)_n
\longrightarrow
\operatorname{Tor}_{i}^{R}(R/(\mathcal{N}_G,x),\K)_n
\longrightarrow\cdots\,.
\end{aligned}
\end{align}
Now, by \Cref{lem:squarefree-betti-vanishing}, we have
\begin{align*}
\dim_{\K}(\operatorname{Tor}_{i+1}^{R}(R/(\mathcal{N}_G,x),\K)_n)&=\beta_{i+1,n}(R/(\NI_G,x))=0,\\
\dim_{\K}(\operatorname{Tor}_{i}^{R}(R/(\mathcal{N}_G,x),\K)_n)&=\beta_{i,n}(R/(\NI_G,x))=0.
\end{align*}
Therefore, from \Cref{eq:14} we obtain $\operatorname{Tor}_{i}^{R}(R/(\mathcal{N}_G:x),\K)_{n-1}\cong \operatorname{Tor}_{i}^{R}(R/\mathcal{N}_G,\K)_n$. Hence, $\beta_{i,n}^R(R/\NI_G)=\beta_{i,n-1}^R(R/(\NI_G:x))$. Now, since $R/(\mathcal{N}_G:x)\cong (S/\mathcal{N}_H)[x]$, tensoring a minimal graded free resolution of $S/\mathcal{N}_H$ over $S$ with $R$ yields a minimal graded free resolution of $R/(\mathcal{N}_G:x)$ over $R$. Consequently, we obtain
\begin{align}\label{eq:15}
\beta_{i,n}^R(R/\mathcal{N}_G)
=
\beta_{i,n-1}^S(S/\mathcal{N}_H).
\end{align}
In particular, $\beta_{\alpha(G),n}^R(R/\mathcal{N}_G)
=
\beta_{\alpha(G),n-1}^S(S/\mathcal{N}_H)$. Moreover, by the above claim we have $\beta_{\alpha(G),n}^R(R/\mathcal{N}_G)
=
\beta_{\alpha(H),n-1}^S(S/\mathcal{N}_H)$. Now, since \(G\) is codismantlable, there exists a finite sequence of graphs
\(
G=G_0,G_1,\ldots,G_{t+1}=\Gamma
\)
such that
\(
G_{i+1}=G_i-x_i\) for  \(0\leq i\leq t,
\)
where \(x_i\) is a codominated vertex of \(G_i\), and \(\Gamma\) is an
edgeless graph. By the above claim, we have
\(
\alpha(G)
=
\alpha(G_1)
=
\cdots
=
\alpha(\Gamma).
\) Therefore, iterating the argument used to establish \Cref{eq:15}, we obtain
\begin{align*}
\beta_{\alpha(G),n}^R(R/\mathcal{N}_G)
=
\beta_{\alpha(\Gamma),n-(t+1)}^T(T/\mathcal{N}_\Gamma),
\end{align*}
where $T=\K[V(\Gamma)]$. Since $\Gamma$ is an edgeless graph, $\NI_{\Gamma}$ is a complete intersection ideal. Hence, the Koszul complex provides a graded minimal free resolution of $T/\mathcal{N}_{\Gamma}$. Note that $|V(\Gamma)|+t+1=|V(G)|=n$. Since $V(\Gamma)=\alpha(\Gamma)$, we have $n-(t+1)=\alpha(\Gamma)$. Thus, $\beta_{\alpha(\Gamma),n-(t+1)}^T(T/\mathcal{N}_\Gamma)=1$, and consequently, $\beta_{\alpha(G),n}^R(R/\mathcal{N}_G)=1$. Therefore, $
\operatorname{reg}(R/\mathcal{N}_G)
\geq n-\alpha(G)=\tau(G)$, as claimed.
\end{proof}
Since every vertex-decomposable graph with no induced cycles of
length $4$ or $5$ \cite[Corollary~9]{BC2014}, and every well-covered graph with no induced
cycles of length $4$, $5$, or $7$ \cite[Theorem~14]{BC2014}, is codismantlable, the following
corollary follows directly from \Cref{thm:codismantlable-regularity}.
\begin{corollary}\label{cor:codismantlable-graph-classes}
Let $G$ be a graph satisfying at least one of the following
conditions:
\begin{enumerate}
    \item $G$ is vertex-decomposable and has no induced cycle of
          length $4$ or $5$.
    \item $G$ is well-covered and has no induced cycle of length
          $4$, $5$, or $7$.
\end{enumerate}
Then $\operatorname{reg}(R/\mathcal{N}_G)\geq \tau(G)$.
\end{corollary}
\begin{remark}
It is natural to ask whether equality holds in
\Cref{thm:codismantlable-regularity}, that is, whether the
regularity always coincides with the vertex cover number. In
fact, the following example shows that the difference between
these two quantities can be arbitrarily large. To see this, let
$m\geq 3$, and let $G_m$ be the graph obtained from $K_{2,m}$
by attaching a leaf $z$ to the vertex $a$, where
$V(K_{2,m})=\{a,b\}\sqcup\{x_1,\ldots,x_m\}$ is the given
bipartition of the vertex set of $K_{2,m}$. Observe that the
leaf $z$ makes $a$ codominated, and deleting $a$ leaves a star
centred at $b$ together with an isolated vertex. Thus, $G_m$ is a codismantlable graph. It is easy to see that $\tau(G_m)=2$.

 Now, $(\mathcal N_{G_m}:a)=(z)+b(x_1,\ldots,x_m)$ and $\mathcal N_{G_m}+(a)=(a,bx_1\cdots x_m)$. Thus, by \cite[Lemma 2.2, Lemma 2.4]{CJRS2025}, $\reg(R/(\NI_{G_m}:a))=1$ and $\reg(R/\mathcal N_{G_m}+(a))=m$. Hence, by \Cref{lem:regularity-colon}, we have
$m\leq\operatorname{reg}(R/\mathcal N_{G_m})\leq\max\{2,m\}=m$. Consequently,
\[
    \operatorname{reg}(R/\mathcal N_{G_m})-\tau(G_m)=m-2,
\]
which is arbitrarily large even with vertex cover number $2$.
\end{remark}
The final result of this section establishes a comparison between
the regularity and the $\mathrm{v}$-number of the closed
neighborhood ideals of several important classes of graphs.
\begin{theorem}\label{cor:v-regularity-graph-classes}
If $G$ is perfect, codismantlable, or simplicial, then
\[
    \mathrm{v}(\mathcal{N}_G)
    \leq \operatorname{reg}(R/\mathcal{N}_G).
\]
In particular, this inequality also holds for graphs whose
matching number coincides with their induced matching number.
This class includes all Cameron-Walker graphs.
\end{theorem}
\begin{proof}
By \cite[Theorem~4.1]{VLS26}, we have
$\mathrm{v}(\mathcal{N}_G)\leq\tau(G)$, where $\tau(G)$ is the
vertex cover number of $G$. For perfect
graphs, by \Cref{co-chordal weakly chordal}, we have
\[
\tau(G)\leq\operatorname{reg}(R/\mathcal{N}_G).
\]
The same bound holds for codismantlable graphs by \Cref{thm:codismantlable-regularity}, and it holds with
equality for simplicial graphs by \Cref{thm: simplicial graph}. Finally, if the matching number of $G$ equals its induced matching
number, then the aforementioned inequality follows from \Cref{thm:cameron-walker}.
Combining the two bounds proves the assertion for these classes.
\end{proof}

\begin{remark}\label{rem:counter}
After the present paper was posted on arXiv, Yusuf Civan informed us that, with the assistance of AI, he had identified a graph \(G\) for which $\mathrm{v}(\mathcal{N}_G)>\operatorname{reg}(R/\mathcal{N}_G)$,
thereby providing a counterexample to \cite[Conjecture 4.9]{VLS26}. The counterexample is presented in a preprint available on his \href{https://sites.google.com/site/ysfcvn/research}{research webpage}.
\end{remark}

\section{Comparison of \(\mathrm{v}\)-number and regularity of powers of the ideal}\label{section 5}

In this section, we compare the $\mathrm{v}$-numbers and regularities
of powers of closed neighborhood ideals for several classes of
graphs. More precisely, we prove that
$\mathrm{v}(\mathcal{N}_G^k)\leq
\operatorname{reg}(R/\mathcal{N}_G^k)$ for every $k\geq 1$
when $G$ is chordal or unicyclic, or 
$\mathcal{N}_G$ has an independent set of generators.
For graphs with at least one leaf and no isolated vertices, we
establish the corresponding inequalities for both ordinary and
symbolic powers whenever
$k\geq\max\{1,\mathrm{v}(\mathcal{N}_G)-1\}$. Moreover, when
the leaves of $G$ form a dominating set, we obtain equality for
every $k\geq 1$. We begin with the following two observations, which
will be useful in the subsequent arguments of this section.
\begin{lemma}\label{forsimplicialvertex}\
Let $I\subseteq R$ be a squarefree monomial ideal
and let $q$ be a monomial. Then
\[
(I^k:q^k)=(I:q)^k
\]
for every $k\geq 1$.
\end{lemma}
\begin{proof}
Since $q(I:q)\subseteq I$, taking the $k^{\text{th}}$ power gives
\(
q^k(I:q)^k\subseteq I^k.
\)
It implies
\(
(I:q)^k\subseteq (I^k:q^k).
\) Conversely, consider a monomial $f\in(I^k:q^k)$.
Since $fq^k\in I^k$, there exist, not necessarily distinct,
minimal monomial generators
$m_1,\ldots,m_k\in\mathcal{G}(I)$ such that
\(
m_1\cdots m_k\mid fq^k.
\)
For each $i$, write
\[
a_i=\gcd(m_i,q),\qquad b_i=\frac{m_i}{a_i}.
\]
Since $I$ is squarefree, it implies
$\gcd(b_i,q)=1$. Moreover, $a_i\mid q$, so
$m_i\mid qb_i$. Hence, $b_i\in(I:q)$. Now, $b_1\cdots b_k\mid m_1\cdots m_k$ and
\(
\gcd(b_1\cdots b_k,q^k)=1.
\)
It follows that $b_1\cdots b_k\mid f$ and
$b_1\cdots b_k\in(I:q)^k$, which implies
$f\in(I:q)^k$. This proves the reverse inclusion.
\end{proof}
\begin{lemma}\label{proposition:simplicial-vertex} 
Let $G$ be a graph with a simplicial vertex $z$, and let
$R=\K[V(G)]$. Set $H=G\setminus N_G[z]$, \(
R_H=\K[V(H)]
\) and $r=|N_G(z)|$. Then
\[
\mathrm{v}(\mathcal{N}_G^{k})
\leq \mathrm{v}(\mathcal{N}_H)+k(r+1)-1
\quad\text{and}\quad
\operatorname{reg}(R/\mathcal{N}_G^{k})
\geq \operatorname{reg}(R/\mathcal{N}_H)+k(r+1)-1.
\]
Consequently, if
$\mathrm{v}(\mathcal{N}_H)\leq
\operatorname{reg}(R/\mathcal{N}_H)$, then
$\mathrm{v}(\mathcal{N}_G^k)
\leq \operatorname{reg}(R/\mathcal{N}_G^k)$
for every $k\geq 1$.
\end{lemma}
\begin{proof}
Observe that $\NI_G=J+(m_{z,G})$, where $J=(m_{u,G}:u\in V(H))$. Moreover, for each $m\in \G(J)$, we have $z\notin\supp(m)$. Let $q=\frac{m_{z,G}}{z}$. Then it is easy to see that
\[
(J:q)=(J:zq)=\mathcal{N}_H
\quad\text{and}\quad
(\mathcal{N}_G:q)=(z)+\mathcal{N}_H.
\]
Now, let $f\in R_H$ be a monomial such that
\(
(\mathcal{N}_H:f)=\mathfrak{p}\) and \(\deg f=\mathrm{v}(\mathcal{N}_H),
\)
where $\mathfrak{p}\in\operatorname{Ass}(\mathcal{N}_H)$. Using the \Cref{forsimplicialvertex}, we obtain
\[
(\mathcal{N}_G^k:q^k)=(\NI_G:q)^{k}
=
\bigl((z)+\mathcal{N}_H\bigr)^k.
\]
Moreover, since $z$ does not divide any generator of
$\mathcal{N}_H$, we have
\[
\begin{aligned}
\bigl((z)+\mathcal{N}_H\bigr)^k:z^{k-1}
=(z)+\mathcal{N}_H.
\end{aligned}
\]
Hence, if for every $k\geq 1$, we set $F_k=z^{k-1}q^k f$, then it follows that
\[
\begin{aligned}
(\mathcal{N}_G^k:F_k)
=\bigl((\mathcal{N}_G^k:q^k):z^{k-1}\bigr):f=\bigl(((z)+\mathcal{N}_H)^k:z^{k-1}\bigr):f=((z)+\mathcal{N}_H):f
=(z)+\mathfrak{p},
\end{aligned}
\]
where $(z)+\mathfrak{p}\in \operatorname{Ass}(\mathcal{N}_G^k)$. Thus, \[
\begin{aligned}
\mathrm{v}(\mathcal{N}_G^k)
&\leq k(r+1)-1+\mathrm{v}(\mathcal{N}_H).
\end{aligned}
\]
Next, for the lower bound, for each $k\ge 1$, we define $J_k=\sum_{j=1}^k(zq)^{k-j}J^j$. Then $\mathcal{N}_G^k=((zq)^k)+J_k$. Observe that $(J:(zq)^{k})=(J:zq)$ for every $k\ge 1$. Hence, \(
(J_k:(zq)^k)=(J:zq)=\mathcal{N}_H
\) since \(
(J:zq)
=((zq)^{k-1}J:(zq)^k)
\subseteq (J_k:(zq)^k)
\subseteq (J:(zq)^k)
=(J:zq),
\)
and $(J:zq)=\mathcal{N}_H$. Note that, for each $k\ge 1$, $z^k$ divides $z^kq^k$, but it does not divide any minimal generator of $J_k$. Hence, $(J_k:(zq)^k)=(J_k:z^{k-1}q^k)$. Therefore, by
\cite[Theorem 2.4]{Sharifan18}, we have 
\[
\begin{aligned}
\operatorname{reg}(R/\mathcal{N}_G^k)
=\max\bigl\{
&\operatorname{reg}(R/J_k),
&k(r+1)-1+
\operatorname{reg}(R_H/\mathcal{N}_H)
\bigr\}.
\end{aligned}
\]
Consequently, $
\operatorname{reg}(R/\mathcal{N}_G^k)
\geq k(r+1)-1+
\operatorname{reg}(R_H/\mathcal{N}_H)$.
It is now easy to see that if
$\mathrm{v}(\mathcal{N}_H)
\leq\operatorname{reg}(R_H/\mathcal{N}_H)$,
then
\(
\mathrm{v}(\mathcal{N}_G^k)
\leq\operatorname{reg}(R/\mathcal{N}_G^k).
\)
This completes the proof.
\end{proof}
We are ready to prove the first main theorem of this section.
\begin{theorem}\label{cor:chordal-powers}
Let $G$ be a chordal graph.
Then
\[
\mathrm{v}(\mathcal{N}_G^k)
\leq \operatorname{reg}(R/\mathcal{N}_G^k)
\]
for every $k\geq 1$.
\end{theorem}
\begin{proof}
Let $z$ be a simplicial vertex of $G$. As before, set
$H=G\setminus N_G[z]$, $R_H=\K[V(H)]$, and $r=|N_G(z)|$.
Since $H$ is an induced subgraph of $G$, it is chordal. If $H=\varnothing$, then $G$ is complete and
$\mathcal{N}_G=(\prod_{x\in V(G)}x)$. Hence,
\[
\mathrm{v}(\mathcal{N}_G^k)
=k(r+1)-1
=\operatorname{reg}(R/\mathcal{N}_G^k).
\]
We may therefore assume that $H\neq\varnothing$. Since $H$ is chordal, using  \cite[Theorem~3.2]{MS26} and \cite[Theorem~4.8]{VLS26} we have \(
\operatorname{reg}(R_H/\mathcal{N}_H)=\tau(H)
\) and $\mathrm{v}(\mathcal{N}_H)\leq\tau(H)$. Therefore, by \Cref{proposition:simplicial-vertex},
\[
\begin{aligned}
\mathrm{v}(\mathcal{N}_G^k)
&\leq \operatorname{reg}(R/\mathcal{N}_G^k).
\end{aligned}
\]
\end{proof}

The regularity of the closed neighborhood ideal of a cycle also
admits a lower bound in terms of its corresponding
$\mathrm{v}$-number, as shown in the following result.
\begin{proposition}\label{cor:cycle-v-regularity}
Let $C_n$ be a cycle on $n\geq 3$ vertices. Then
\[
\mathrm{v}(\mathcal{N}_{C_n})\leq \operatorname{reg}(R/\mathcal{N}_{C_n}).
\]
\end{proposition}
\begin{proof}
Since $\mathcal{N}_{C_n}$ is the $3$-path ideal of $C_n$,
\cite[Corollary~5.5]{AlilooeeFaridi15} gives, on writing
$n=4q+r$ with $0\leq r\leq 3$,
\[
\operatorname{reg}(R/\mathcal{N}_{C_n})=
\begin{cases}
2q, & r=0,\\
2q+r-1, & r\neq 0.
\end{cases}
\]
It follows that
\(
2\left\lfloor\frac{n+1}{4}\right\rfloor
\leq \operatorname{reg}(R/\mathcal{N}_{C_n}).
\)
Now, for $n\geq 7$, we have
\(
\frac{n+5}{6}\leq \frac{n+1}{4}.
\)
Therefore, using \cite[Theorem~5.1]{JLSS2026}, we obtain
\[
\mathrm{v}(\mathcal{N}_{C_n})
=2\left\lceil\frac{n}{6}\right\rceil
=2\left\lfloor\frac{n+5}{6}\right\rfloor
\leq 2\left\lfloor\frac{n+1}{4}\right\rfloor
\leq \operatorname{reg}(R/\mathcal{N}_{C_n}).
\]
For $3\leq n\leq 6$, both
$2\left\lfloor\frac{n+5}{6}\right\rfloor$ and
$2\left\lfloor\frac{n+1}{4}\right\rfloor$ equal $2$,
and hence, the same conclusion holds. Thus, for each $n\ge 3$, we have
$\mathrm{v}(\mathcal{N}_{C_n})\leq \operatorname{reg}(R/\mathcal{N}_{C_n})$.
\end{proof}
We combine \Cref{proposition:simplicial-vertex} and
\Cref{cor:cycle-v-regularity} to compare the $\mathrm{v}$-number
and the regularity of the closed neighborhood ideal of a graph
containing at most one cycle. 
\begin{theorem}\label{thm:unicyclic-v-regularity} 
Let $G$ be a graph containing at most one cycle.
Then
\[
\mathrm{v}(\mathcal{N}_G)\leq \operatorname{reg}(R/\mathcal{N}_G).
\]
\end{theorem}
\begin{proof}

The proof is by induction on $|V(G)|$. 

\noindent\textbf{Case 1: $G$ is connected.}
Suppose that $G$ contains a simplicial vertex $z$. Set
$H=G\setminus N_G[z]$ and $R_H=\K[x_v:x_v\in V(H)]$.
Then $H$ has fewer vertices than $G$ and contains at most one cycle.
Thus, by the induction hypothesis,
\[
\mathrm{v}(\mathcal{N}_H)\leq \operatorname{reg}(R_H/\mathcal{N}_H).
\]
Applying \Cref{proposition:simplicial-vertex}, we obtain
\[
\mathrm{v}(\mathcal{N}_G)
\leq \mathrm{v}(\mathcal{N}_H)+\deg_G(z)
\leq \operatorname{reg}(R_H/\mathcal{N}_H)+\deg_G(z)
\leq \operatorname{reg}(R/\mathcal{N}_G).
\]
Next, suppose $G$ contains no simplicial vertex. Then $G$ is a cycle. Hence the desired inequality follows from \Cref{cor:cycle-v-regularity}.

\noindent\textbf{Case 2: $G$ is disconnected.}
Let $G_1,\ldots,G_r$ be the connected components of $G$, and set
$R_i=\K[x_v:x_v\in V(G_i)]$ for $1\leq i\leq r$.
Atmost  one component is unicyclic, while the remaining components
are trees. Therefore, by the induction hypothesis and by \cite[Theorem~4.8]{VLS26}, we have
\[
\mathrm{v}(\mathcal{N}_{G_i})
\leq \operatorname{reg}(R_i/\mathcal{N}_{G_i})
\qquad\text{for every }1\leq i\leq r.
\]
Now, by the additivity property of $\mathrm{v}$-number (\cite[Proposition 3.9]{SahaSen2022}) and the regularity (\cite[cf. Lemma 2.2]{CJRS2025}) we obtain the following:
\[
\mathrm{v}(\mathcal{N}_G)=\sum_{i=1}^{r}\mathrm{v}(\mathcal{N}_{G_i}),
\qquad
\operatorname{reg}(R/\mathcal{N}_G)
=\sum_{i=1}^{r}\operatorname{reg}(R_i/\mathcal{N}_{G_i}).
\]
Consequently,
\[
\mathrm{v}(\mathcal{N}_G)
=\sum_{i=1}^{r}\mathrm{v}(\mathcal{N}_{G_i})
\leq \sum_{i=1}^{r}\operatorname{reg}(R_i/\mathcal{N}_{G_i})
=\operatorname{reg}(R/\mathcal{N}_G),
\]
as desired.
\end{proof}
In the following theorem, we establish the desired inequality for all
powers of closed neighborhood ideals of unicyclic graphs.
\begin{theorem}\label{thm:unicyclic-powers} 
Let $G$ be a unicyclic graph. Then $\mathrm{v}(\mathcal{N}_G^k)\leq \operatorname{reg}(R/\mathcal{N}_G^k)$ for every integer $k\geq 1$.
\end{theorem}
\begin{proof}
We divide the proof into two cases.

\textbf{Case 1:} $G$ has a leaf, say $z$. As before, set $H=G\setminus N_G[z]$ and $R_H=\K[V(H)]$. Since $\deg_G(z)=1$, by \Cref{proposition:simplicial-vertex}, we have $\mathrm{v}(\mathcal{N}_G^k)\leq 2k-1+\mathrm{v}(\mathcal{N}_H)$ and $\operatorname{reg}(R/\mathcal{N}_G^k)\geq 2k-1+\operatorname{reg}(R_H/\mathcal{N}_H)$. The graph $H$, though possibly disconnected, contains at most one cycle. Thus, by \Cref{thm:unicyclic-v-regularity}, we have $\mathrm{v}(\mathcal{N}_H)\leq \operatorname{reg}(R_H/\mathcal{N}_H)$. Consequently,
\[
\mathrm{v}(\mathcal{N}_G^k)\leq 2k-1+\mathrm{v}(\mathcal{N}_H)
\leq 2k-1+\operatorname{reg}(R_H/\mathcal{N}_H)
\leq \operatorname{reg}(R/\mathcal{N}_G^k).
\]

\textbf{Case 2:} $G$ has no leaf. Then $G=C_n$ for some $n\geq 3$. Write $\mathcal{N}_{C_n}=(x_ix_{i+1}x_{i+2}:1\leq i\leq n)$, where $x_{n+1}=x_1$ and $x_{n+2}=x_2$. By \cite[Theorem~5.1]{JLSS2026}, we have $\mathrm{v}(\mathcal{N}_{C_n})=2\lceil n/6\rceil$. Since $\Delta(C_n)=2$, using \Cref{thm:v-stability}, one can observe that $\mathrm{v}(\mathcal{N}_{C_n}^k)\leq 3(k-1)+2\lceil n/6\rceil$. Moreover, since $\mathcal{N}_{C_n}^k$ is generated in degree $3k$, we have $\operatorname{reg}(R/\mathcal{N}_{C_n}^k)\geq 3k-1$. We now consider the following three subcases.

\textbf{Case 2(a):} $3\leq n\leq 6$. Here $\lceil n/6\rceil=1$. Therefore, $\mathrm{v}(\mathcal{N}_{C_n}^k)\leq 3(k-1)+2=3k-1\leq\operatorname{reg}(R/\mathcal{N}_{C_n}^k)$.

\textbf{Case 2(b):} $n=7$. For $k=1$, the desired inequality follows from \Cref{thm:unicyclic-v-regularity}. Suppose that $k\geq 2$. Set $\mathfrak{p}=(x_1,x_2,x_5)$, $q=x_3x_4x_5$ and $F_k=q^{k-1}x_6x_7$. Clearly, $\mathcal{N}_{C_n}\subseteq\mathfrak{p}$. Moreover, $x_1F_k=q^{k-1}(x_6x_7x_1)\in \mathcal{N}_{C_n}^k$, $x_2F_k=q^{k-2}(x_2x_3x_4)(x_5x_6x_7)\in \mathcal{N}_{C_n}^k$ and $x_5F_k=q^{k-1}(x_5x_6x_7)\in \mathcal{N}_{C_n}^k$. Thus $\mathfrak{p}\subseteq(\mathcal{N}_{C_n}^k:F_k)$. Moreover, since $\mathcal{N}_{C_n}^k\subseteq\mathfrak{p}^k$, we have $(\mathcal{N}_{C_n}^k:F_k)\subseteq(\mathfrak{p}^k:F_k)=\mathfrak{p}$. Consequently, $(\mathcal{N}_{C_n}^k:F_k)=\mathfrak{p}$, and hence $\mathrm{v}(\mathcal{N}_{C_n}^k)\leq\deg F_k=3k-1\leq\operatorname{reg}(R/\mathcal{N}_{C_n}^k)$.

\textbf{Case 2(c):} $n\geq 8$. Let $S=\K[x_1,\ldots,x_{n-1}]$ and $T=(x_ix_{i+1}x_{i+2}:1\leq i\leq n-3)\subseteq S$. Thus $T$ is the $3$-path ideal of the path on $x_1,\ldots,x_{n-1}$. The image of $\mathcal{N}_{C_n}$ under the quotient map $R\longrightarrow R/(x_n)\cong S$ is $T$, and hence $R/(\mathcal{N}_{C_n}^k,x_n)\cong S/T^k$. By \Cref{lem:regularity-colon}, we have $\operatorname{reg}(R/\mathcal{N}_{C_n}^k)\geq\operatorname{reg}(R/(\mathcal{N}_{C_n}^k,x_n))=\operatorname{reg}(S/T^k)$. Moreover, by \cite[Corollary 3.10]{BCV24}, we already have $\operatorname{reg}(S/T^k)\ge 3(k-1)+2\left\lfloor\frac{n}{4}\right\rfloor$. Now put $t=\lfloor n/4\rfloor$. Since $n\geq8$, we have $t\geq2$, and $n\leq4t+3\leq6t$. Thus $\lceil n/6\rceil\leq t=\lfloor n/4\rfloor$. Therefore,
\[
\mathrm{v}(\mathcal{N}_{C_n}^k)\leq3(k-1)+2\left\lceil\frac{n}{6}\right\rceil
\leq3(k-1)+2\left\lfloor\frac{n}{4}\right\rfloor
\leq\operatorname{reg}(R/\mathcal{N}_{C_n}^k).
\]
This completes the proof.
\end{proof}
The following two results compare the $\V$-number of ordinary and symbolic powers for an important class of graphs to the regularity of the corresponding ideals.
\begin{theorem}\label{prop:leaf-asymptotic}
Let $G$ be a finite simple graph having a leaf and no isolated vertices. Then
\[
\mathrm{v}(\mathcal{N}_G^k)\leq \operatorname{reg}(R/\mathcal{N}_G^k)
\]
for every integer $k\geq\max\{1,\mathrm{v}(\mathcal{N}_G)-1\}$. Moreover, if the leaves dominate $G$, then equality holds for every $k\geq1$.
\end{theorem}
\begin{proof}
 By \Cref{thm:leaf-stability}, we have $\mathrm{v}(\mathcal{N}_G^k)\leq 2(k-1)+\mathrm{v}(\mathcal{N}_G)$. Let $d$ be the largest degree of a minimal monomial generator of $\mathcal{N}_G$.

\noindent
 {\bf Case 1:} $d\geq3$. Choose a minimal generator $m$ of $\mathcal{N}_G$ with $\deg m=d$. Since $\mathcal{N}_G$ is squarefree, $m^k$ is a minimal generator of $\mathcal{N}_G^k$. Consequently, $\operatorname{reg}(R/\mathcal{N}_G^k)\geq kd-1$. Hence,
\[
\begin{aligned}
\operatorname{reg}(R/\mathcal{N}_G^k)-\mathrm{v}(\mathcal{N}_G^k)
&\geq kd-1-2(k-1)-\mathrm{v}(\mathcal{N}_G)\\
&\geq k+1-\mathrm{v}(\mathcal{N}_G)\\
&\geq 0,
\end{aligned}
\]
for every $k\geq\max\{1,\mathrm{v}(\mathcal{N}_G)-1\}$.

\noindent
 {\bf Case 2:} $d=2$. Since $G$ has no isolated vertices,
the minimal generators of $\mathcal{N}_G$ are precisely the
monomials corresponding to the leaf edges of $G$. In particular, the leaves dominate $G$.
Let $F$ be the spanning subgraph of $G$ consisting of these
leaf edges. Then $F=S_1\sqcup\cdots\sqcup S_r$ is a disjoint
union of $r$ stars, and $\mathcal{N}_G=I(F)$, where $I(F)$
denotes the edge ideal of $F$.
For a star $S_i$ with center $c_i$ and a leaf vertex $z_{i1}$, we have
\(
(I(S_i)^k:c_i^{k-1}z_{i1}^k)=(c_i).
\)
Thus $\mathrm{v}(I(S_i)^k)\leq2k-1$. On the other hand,
by \cite[Lemma~3.1]{BMS2026}, we have
$\mathrm{v}(I(S_i)^k)\geq2k-1$.
Therefore, $\mathrm{v}(I(S_i)^k)=2k-1$ for every $k\geq1$.
Since the ideals $I(S_1),\ldots,I(S_r)$ have pairwise
disjoint supports, by \cite[Theorem~5.2]{FicarraMarques25},
we obtain $\mathrm{v}(\mathcal{N}_G^k)=\mathrm{v}(I(F)^k)
=2k+r-2$ for every $k\geq1$.
Moreover, since $F$ is a star forest with induced matching
number $\nu(F)=r$, by \cite[Theorem~4.7]{BHT2015}, we have
\(
\operatorname{reg}(R/\mathcal{N}_G^k)
=\operatorname{reg}(R/I(F)^k)
=2k+\nu(F)-2=2k+r-2.
\)
Consequently,
\[
\mathrm{v}(\mathcal{N}_G^k)
=\operatorname{reg}(R/\mathcal{N}_G^k)
=2k+r-2
\]
for every $k\geq1$, as claimed.

Finally, if the leaves dominate $G$, then
$\mathcal{N}_G$ is generated precisely by the leaf edges,
so $d=2$. Hence, by Case 2 above, the equality holds for every $k\geq1$. 
\end{proof}
\begin{theorem}\label{prop:leaf-asymptotic-symbolic}
Let $G$ be a finite simple graph having a leaf and no isolated vertices.
Then
\[
\mathrm{v}(\mathcal{N}_G^{(k)})
\leq \operatorname{reg}(R/\mathcal{N}_G^{(k)})
\]
for every integer $k\geq\max\{1,\mathrm{v}(\mathcal{N}_G)-1\}$.
Moreover, if the leaves dominate $G$, then equality holds for every
$k\geq1$.
\end{theorem}
\begin{proof}
By \Cref{thm:leaf-stability}, we have 
\(
\mathrm{v}(\mathcal{N}_G^{(k)})
\leq 2(k-1)+\mathrm{v}(\mathcal{N}_G).
\) Let $d$ be the largest degree of a minimal monomial generator of
$\mathcal{N}_G$. As before, we divide the proof into two subcases.

\noindent
{\bf Case 1:} $d\geq3$. Choose a minimal generator
$m$ of $\mathcal{N}_G$ with $\deg(m)=d$. By \cite[cf. Lemma 4.2]{DHNT2021} we have that $m^k$ is a
minimal generator of $\mathcal{N}_G^{(k)}$. Therefore, $\operatorname{reg}(R/\mathcal{N}_G^{(k)})\geq kd-1$.
Hence,
\[
\operatorname{reg}(R/\mathcal{N}_G^{(k)})
-\mathrm{v}(\mathcal{N}_G^{(k)})
\geq kd-1-2(k-1)-\mathrm{v}(\mathcal{N}_G)\geq k+1-\mathrm{v}(\mathcal{N}_G)\geq0
\]
for every $k\geq\max\{1,\mathrm{v}(\mathcal{N}_G)-1\}$.

\noindent
{\bf Case 2:} $d=2$. Proceeding as before, we observe that $\mathcal{N}_G=I(F)$, where $F$ is a star forest. In particular, $F$
is bipartite. Thus, we have $\mathcal{N}_G^{(k)}=I(F)^{(k)}=I(F)^k=\mathcal{N}_G^k$ for every $k\geq1$. Therefore, by a similar calculation as in \Cref{prop:leaf-asymptotic}, we obtain
\[
\mathrm{v}(\mathcal{N}_G^{(k)})
=\operatorname{reg}(R/\mathcal{N}_G^{(k)})
=2k+r-2
\]
for every $k\geq1$, where $r$ is the number of star components of $F$.

Finally, if the leaves dominate $G$, then
$\mathcal{N}_G$ is generated precisely by the leaf edges,
so $d=2$. Hence, by Case 2 above, the equality holds for every $k\geq1$. This completes the proof.
\end{proof}
As the final result of this paper, we establish an upper bound for
the $\mathrm{v}$-number of all powers of closed neighborhood ideals
in terms of their regularity, for graphs whose minimal generators
correspond to an independent set of vertices. In fact, we prove the
following more general result.
\begin{theorem}\label{thm:independent-generators-powers}
Let $G$ be a graph with an independent set $A\subseteq V(G)=\{x_1,\ldots,x_n\}$ such that $\mathcal N_G=(m_{a,G}:a\in A)$. Then, for every $a\in A$ and every $k\geq1$, we have
\[
\mathrm{v}(\mathcal N_G^k)
\leq \tau(G)+(k-1)|N_G[a]|
\leq \operatorname{reg}(R/\mathcal N_G^k).
\]
\end{theorem}
\begin{proof}
 Since $A$ is independent, for each $u\in A$, we have $N_G[u]\cap A=\{u\}$. In particular, among the minimal generators \(\{m_{a,G}:a\in A\}\), the variable \(u\) divides only \(m_{u,G}\). We proceed to show that $|A|=\alpha(G)$. Indeed, let $A'$ be an arbitrary independent set of $G$. Then for each $y\in A'$, $m_{y,G}\in \NI_G$, and hence, there exists some $x_i\in A$ such that $N_G[x_i]\subseteq N_G[y]$. Let $a_y=\min_{i}\{x_i\mid x_i\in A\text{ and } N_G[x_i]\subseteq N_G[y]\}$. Note that if $y\neq y'$ and $a_y= a_{y'}$, then $N_G[a_y]\subseteq N_G[y]$ and $N_G[a_{y}]\subseteq N_G[y']$, which in turn, implies that $\{y,y'\}\in E(G)$, a contradiction. Thus, the map 
\begin{align*}
    \phi: A'&\longrightarrow A\\
    y&\mapsto a_y
\end{align*}
is a well-defined injective map. Consequently, $|A|=\alpha(G)$.

Now, fix some $a\in A$, and let $q=m_{a,G}$ with $d=|N_G[a]|$. Let $B=V(G)\setminus A$, $f=\prod_{v\in B}v$ and $\mathfrak{p}=(u:u\in A)$. Note that $|B|=\tau(G)$. Since $A$ is independent, $m_{u,G}\mid uf$ for each $u\in A$. For each $k\geq1$, set $F_k=q^{k-1}f$. Then $uF_k=ufq^{k-1}\in\mathcal N_G^k$ for every $u\in A$, and hence $\mathfrak{p}\subseteq(\mathcal N_G^k:F_k)$. We proceed to show that $\mathfrak{p}=(\mathcal N_G^k:F_k)$. Indeed, since $\mathcal N_G\subseteq\mathfrak{p}$, we have $\mathcal N_G^k\subseteq\mathfrak{p}^k$. Moreover, $f$ contains no variable belonging to $A$, while $q$ contains precisely one such variable, namely $a$. Consequently, the total exponent of the variables belonging to $\mathfrak{p}$ in $F_k$ is exactly $k-1$. Thus,
\(
(\mathcal N_G^k:F_k)\subseteq(\mathfrak{p}^k:F_k)=\mathfrak{p}.
\)
Hence, $(\mathcal N_G^k:F_k)=\mathfrak{p}$, where $\mathfrak{p}\in\operatorname{Ass}(\mathcal N_G^k)$, as required. Therefore,
\begin{align}\label{equindenpent1}
\mathrm{v}(\mathcal N_G^k)\leq\deg F_k=(k-1)d+\tau(G).
\end{align}

Next, for the lower bound of regularity, we take $H=G\setminus N_G[a]$, $R_H=\mathbb{K}[V(H)]$, $A'=A\setminus\{a\}$, and $J=(m_{u,G}:u\in A')$.

\noindent
{\bf Claim:} $(J:q)=\mathcal N_H$.

\noindent
{\bf Proof of Claim:} First we show that $\mathcal N_H=(m_{u,H}:u\in A')$. Indeed, since $A$ is an independent set, we have $A'\subseteq V(H)$, and hence, $(m_{u,H}:u\in A')\subseteq \mathcal N_H$. Moreover, if $m\in \G(\NI_H)$, then $m=m_{\theta,H}$ for some $\theta\in V(H)$. Since $m_{\theta,G}\in\NI_G$, we have that $N_G[a_1]\subseteq  N_G[\theta]$ for some $a_1\in A$. Observe that $a_1\neq a$ since $\theta\in V(H)$. Hence, $a_1\in A\cap V(H)=A'$. Also, $N_H[\theta]=N_G[\theta]\setminus N_G[a]\supseteq N_G[a_1]\setminus N_G[a]=N_H[a_1]$.
Thus, $m\in (m_{u,H}:u\in A')$. Therefore, $\mathcal N_H=(m_{u,H}:u\in A')$, as required. Moreover, it is now easy to see that 
\[
\NI_H=(m_{u,H}:u\in A')=\left( \frac{\lcm(m_{u,G},q)}{q}: u\in A'\right)=(J:q).
\]
This completes the proof of the claim.

Note that $\NI_H$ has an independent set of generators and $\alpha(H)=|A'|$. Thus, using \cite[Theorem~3.6]{MS26}, we obtain
\begin{align}\label{eq 8}
\operatorname{reg}(R_H/\mathcal N_H)
=\tau(H)=|V(H)|-|A'|
=\tau(G)-d+1.
\end{align}
Now, for every $k\geq1$, let us define $J_k=J\mathcal N_G^{k-1}$. Since $\NI_G=q+J$, we have  $J_k=\sum_{j=1}^kq^{k-j}J^j$. Moreover, $\mathcal N_G^k=(q^k)+J_k$ and $q^{k-1}J\subseteq J_k\subseteq J$. On the other hand, $(J: q)=(J:q^k)$ since $J$ is squarefree. Hence, $
(J:q)=(q^{k-1}J:q^k)
\subseteq(J_k:q^k)
\subseteq(J:q^k)=(J:q)$.
Therefore, $(J_k:q^k)=(J:q)=\mathcal N_H$. Note that $a^k$ divides $q^k$, but does not divide any minimal generator of $J_k$. Thus, using \cite[Theorem~2.4]{Sharifan18} for the graded short exact sequence
\[
0\longrightarrow R/\mathcal N_H(-kd)
\xrightarrow{\ \cdot q^k\ }R/J_k
\longrightarrow R/\mathcal N_G^k\longrightarrow0,
\]
we obtain
\[
\operatorname{reg}(R/\mathcal N_G^k)
=\max\bigl\{\operatorname{reg}(R/J_k),\,
kd-1+\operatorname{reg}(R_H/\mathcal N_H)\bigr\}.
\]
In particular, using \Cref{eq 8} we get \begin{align}\label{equindenpent2}
\operatorname{reg}(R/\mathcal N_G^k)
\geq kd-1+\operatorname{reg}(R_H/\mathcal N_H)
=kd-1+\tau(G)-d+1
=(k-1)d+\tau(G).
\end{align}
Now, combining inequalities (\Cref{equindenpent1}) and (\Cref{equindenpent2}) , we conclude that
\[
\mathrm{v}(\mathcal N_G^k)
\leq\tau(G)+(k-1)|N_G[a]|
\leq\operatorname{reg}(R/\mathcal N_G^k)
\]
for every $a\in A$ and every $k\geq1$. This completes the proof of the theorem.
\end{proof}
The following result follows immediately from \Cref{thm:independent-generators-powers} and the proof of \Cref{thm:cameron-walker}.
\begin{corollary}
    Let $G$ be a graph such that $\nu(G)=a(G)$. Then for each positive integer $k$ we have 
    \[
\mathrm{v}(\mathcal{N}_G^{k})
\leq \operatorname{reg}(R/\mathcal{N}_G^{k}).
\]
In particular, if $G$ is a Cameron-Walker graph, then for each integer $k\ge 1$, $\mathrm{v}(\mathcal{N}_G^{k})
\leq \operatorname{reg}(R/\mathcal{N}_G^{k})$.
\end{corollary}

\noindent\textbf{Data availability statement.} Data sharing does not apply to this article as no new data were created or
analyzed in this study.

\noindent\textbf{Conflict of Interest Statement.} The authors declare that there are no conflicts of interest regarding the publication of this paper.

\noindent\textbf{AI Use.} The authors acknowledge the use of AI tools for assisting with the literature survey and improving the grammar and language of the manuscript.

\noindent\textbf{Acknowledgment.} Saha is partially supported by the Anusandhan National Research Foundation (ANRF), Government of India, through the ARG-MATRICS grant (Grant No. ANRF/ARGM/2025/002203/MTR).
\bibliographystyle{abbrv}
		\bibliography{Ref}

\end{document}